\documentclass{amsart}

\usepackage[T1]{fontenc}
\usepackage{mathpazo}

\usepackage{microtype}
\usepackage{mathtools,amssymb}
\usepackage{graphicx,caption,booktabs}
\usepackage{enumitem,needspace}
\usepackage[hidelinks,hypertexnames=false]{hyperref}

\allowdisplaybreaks
\numberwithin{equation}{section}

\theoremstyle{plain}
\newtheorem{theorem}{Theorem}[section]
\newtheorem{lemma}[theorem]{Lemma}
\newtheorem{proposition}[theorem]{Proposition}
\newtheorem{corollary}[theorem]{Corollary}

\theoremstyle{definition}
\newtheorem{assumption}[theorem]{Assumption}
\newtheorem{definition}[theorem]{Definition}

\theoremstyle{remark}
\newtheorem{remark}[theorem]{Remark}

\newcommand*{\R}{\mathbb{R}}

\newcommand*{\cD}{\mathcal{D}}
\newcommand*{\cF}{\mathcal{F}}
\newcommand*{\cJ}{\mathcal{J}}
\newcommand*{\cL}{\mathcal{L}}
\newcommand*{\cR}{\mathcal{R}}
\newcommand*{\cT}{\mathcal{T}}

\newcommand*{\bkap}{\boldsymbol{\kappa}}

\DeclareMathOperator{\divv}{div}
\DeclareMathOperator{\Div}{Div}
\DeclareMathOperator{\curl}{curl}
\DeclareMathOperator{\diag}{diag}
\DeclareMathOperator{\dist}{dist}
\DeclareMathOperator{\dom}{dom}
\DeclareMathOperator{\Span}{span}
\DeclareMathOperator*{\esssup}{ess\,sup}

\DeclarePairedDelimiter{\norm}{\lVert}{\rVert}
\DeclarePairedDelimiter{\abs}{\lvert}{\rvert}
\DeclarePairedDelimiter{\set}{\{}{\}}
\DeclarePairedDelimiterX{\pair}[2]{\langle}{\rangle}{#1,#2}

\newcommand*{\pt}{\partial_t}
\newcommand*{\dd}{\mathop{}\!\mathrm{d}}
\newcommand*{\dt}{\dd t}
\newcommand*{\ds}{\dd s}
\newcommand*{\dy}{\dd y}

\newcommand*{\Yad}{Y_{\mathrm{ad}}}
\newcommand*{\Yar}{Y_{\mathrm{ad}}^{\mathrm{reg}}}
\newcommand*{\Xreg}{X^{\mathrm{reg}}}
\newcommand*{\Xregzero}{X_0^{\mathrm{reg}}}
\newcommand*{\XregG}{X_G^{\mathrm{reg}}}
\newcommand*{\YE}{Y_E}
\newcommand*{\Vad}{V_{\mathrm{ad}}}

\newcommand*{\Gnat}{G_{\mathrm{nat}}}
\newcommand*{\Kd}{K_{\mathrm{dist}}}
\newcommand*{\Lini}{L_{\mathrm{ini}}}
\newcommand*{\uin}{u_{\mathrm{in}}}
\newcommand*{\Qe}{Q_{\mathrm{en}}}
\newcommand*{\cgr}{c_{\mathrm{gr}}}
\newcommand*{\Cvol}{C_{\mathrm{vol}}}
\newcommand*{\Cgraph}{C_{\mathrm{graph}}}

\title[Space-time least squares with boundary data]{Space-time least squares for evolution equations with boundary data}
\author{Robin Smeets}

\address{Korteweg--de Vries Institute for Mathematics,
University of Amsterdam,
P.O. Box 94248,
1090 GE Amsterdam,
The Netherlands}
\email{r.k.h.smeets@uva.nl}

\date{\today}

\hypersetup{pdftitle={Space-time least squares for evolution equations with boundary data},pdfauthor={Robin Smeets}}

\begin{document}

\begin{abstract}
Motivated by the linear wave equation, we study space-time least-squares methods for first-order evolution equations with time-dependent coefficients and inhomogeneous boundary conditions. For a general class of spatial operators, we prove well-posedness of the continuous problem and density of regular functions in the corresponding graph spaces. We impose boundary conditions weakly by integration by parts and characterize the boundary data that can be prescribed independently of the forcing and initial values. The natural norm of these data equals the weighted space-time \(L^2\)-norm of the solution with zero forcing and initial value. We establish quasi-optimality of conforming least-squares approximations and prove convergence under a spatial approximation assumption. We further characterize when the least-squares residual provides a reliable and efficient a posteriori error estimator in the graph norm. The analysis covers mixed Dirichlet, Neumann and absorbing boundary conditions. We illustrate the method numerically for heat transport with relaxation.
\end{abstract}
\maketitle
\enlargethispage{-0.8\baselineskip}

\section{Introduction}
\label{sec:introduction}
We study conforming space-time least squares for linear evolution equations on a finite interval $J=(0,T)$ with values in a Hilbert space $H$. For regular fields the equation reads
\[
    LU = M(t)\pt U + KU + N(t)U = f, \qquad U(0) = U_0.
\]

\noindent Here $K$ is a fixed spatial operator. The coefficients $M$ and $N$ may depend on time, with $M$ uniformly positive.

Throughout the paper we use the linear wave equation to illustrate the results for general $K$ satisfying Assumption~\ref{ass:realization-and-coefficients}. With $U=(v,\sigma)$, $M=I$, $N=0$ and $K(v,\sigma)=(-\divv\sigma,-\nabla v)$ we obtain
\begin{equation}\label{eq:wave-introduction}
    \begin{gathered}
        \pt v-\divv\sigma=f_v,\qquad \pt\sigma-\nabla v=f_\sigma
            \quad\text{in }Q,\\
        v=g \quad\text{on }\Sigma,\qquad (v,\sigma)(0)=(v_0,\sigma_0)\quad\text{in }\Omega .
    \end{gathered}
\end{equation}
Here $\Omega\subset\R^d$ is a bounded Lipschitz polyhedron, $Q=J\times\Omega$ and $\Sigma=J\times\partial\Omega$. In acoustics $v$ denotes the pressure and $-\sigma$ the velocity.

The motivation behind this work was to extend the results of~\cite{FGK26} for~\eqref{eq:wave-introduction} with $g=0$ to mixed inhomogeneous boundary conditions. This led us to ask which properties of $K$ and its domain suffice for well-posedness and conforming least-squares approximation. Answering this question required us to generalize some of the arguments in~\cite{FGK26} and to develop different proofs for others. In particular, the proof of well-posedness therein makes use of weak and ultraweak formulations of the second-order wave equation. Since such a second-order formulation need not be available for general $K$, we work directly with the first-order system. In doing so, we were led to the Hilbert space framework for Friedrichs systems developed in~\cite{EGC07} to treat the spatial boundary conditions. For the treatment of time-dependent coefficients, we draw on the theory of evolutionary equations presented in~\cite{PTWW13,STW22}.

For zero boundary pressure we recover the trial space and least-squares functional of~\cite{FGK26} in Corollaries~\ref{cor:wave-homogeneous} and~\ref{cor:wave-affine}, respectively. In Section~\ref{subsec:mixed-scalar-vector} we prescribe pressure on one part of the boundary, normal flux on another and an absorbing condition on the remainder. In Section~\ref{subsec:other-applications} we give further examples of equations to which our results apply.

Under Assumption~\ref{ass:realization-and-coefficients} we obtain the following results.

\begin{enumerate}[label=\textup{(\arabic*)},leftmargin=*]
\item \textbf{Initial traces, homogeneous well-posedness and regular approximation.}
For homogeneous spatial boundary conditions, the map $U\mapsto(LU,U(0))$ is an isomorphism from the corresponding graph space onto $L^2(J;H)\times H$. Each solution is strongly continuous on $[0,T]$ and attains its prescribed initial value in $H$ (Theorem~\ref{thm:homogeneous-isomorphism}). Regular fields are dense in the graph space both with and without these boundary conditions (Lemma~\ref{lem:evolution-graph-density}).

\item \textbf{Independent boundary data and their natural norm.}
We characterize the boundary data that can be prescribed independently of the forcing and initial data. The natural norm of a boundary datum equals the weighted space-time norm of the solution driven by that datum alone. With this boundary norm, the map taking a field to its forcing, initial state and boundary datum is an isomorphism from the full graph space onto the product of the three data spaces (Theorem~\ref{thm:boundary-range-and-norm}).

\item \textbf{Residual estimates for a prescribed boundary norm.}
Suppose the prescribed boundary space embeds continuously into the admissible space above. The product norm of the forcing, initial and boundary mismatches bounds the solution error in the original graph norm. Including the boundary error in the prescribed norm gives a two-sided estimate. For the graph error alone, the estimate is two-sided precisely when the boundary norms are equivalent on the chosen data (Theorem~\ref{thm:prescribed-boundary-norm}).

\item \textbf{Conforming approximation of fields and boundary data.}
Under the stated assumptions on a fixed spatial boundary operator, regular fields approximate the solution in graph norm and its boundary values in the prescribed norm (Proposition~\ref{prop:boundary-graph-density}). Approximating products of smooth time functions and fields from a dense spatial class then gives conforming convergence for all admissible data. Rates require additional regularity (Theorem~\ref{thm:spatial-core-convergence}).
\end{enumerate}

The established isomorphisms between the trial and data spaces imply that the least-squares functionals are equivalent to the squared errors in the corresponding trial norms. Quasi-optimality of the conforming least-squares approximations then follows by a standard argument using the minimizing property of the discrete solution (Proposition~\ref{prop:conforming-least-squares}).

\subsection{Relation to existing work}
\label{subsec:related-work}
The proof of the graph isomorphism in~\cite{FGK26} uses weak and ultraweak formulations of the second-order wave equation. We work directly with the first-order system. On a hyperrectangle, reflection and smoothing give density for zero pressure and zero initial data, with zero terminal data for the adjoint~\cite[Section~4]{GS19}. Our density argument uses averaging in time and allows arbitrary initial values.

The Hilbert-space theory of Friedrichs systems characterizes admissible spatial domains without classical traces and identifies the range of the spatial boundary form by cancellation on the minimal domain~\cite[Lemma~2.4]{EGC07}. On a finite time interval integration by parts also produces an initial term. In Theorem~\ref{thm:boundary-range-and-norm} we distinguish the two contributions by allowing the tests to be nonzero at $t=0$.

For time-independent abstract Friedrichs systems, a semigroup formula gives strong continuity for arbitrary initial states and $L^1$-in-time forcing~\cite[Corollary~1]{BE16}. When $M$ and $M^{-1}$ are strongly $C^1$ in time, applying~\cite[Proposition~2.3]{SW10} to the maximal dissipative operator $-B$ gives a strongly continuous evolution family for $M\partial_t U+BU=0$. For the graph approximation in Section~\ref{sec:homogeneous-boundary} we assume $M\in W^{1,\infty}(J;\cL(H))$ and $N$ uniformly bounded with $t\mapsto N(t)v$ strongly measurable for each $v\in H$.

On the entire time axis, bounded causal inverses on exponentially weighted spaces are available for skew-selfadjoint spatial operators and possibly degenerate time-dependent leading coefficients~\cite[Theorems~2.13 and~2.15]{PTWW13}. After extension of the coefficients, the whole-line result in~\cite[Theorem~16.3.1]{STW22} gives such an inverse for the closure of our operator on regular fields with homogeneous spatial conditions. For autonomous wave systems with convolutional memory, time mollification gives strong solutions with mollified forcing and leads to an energy estimate for causal weak solutions~\cite[Proposition~1 and Theorem~5]{BSS13}. Related time regularization and graph-norm approximation are developed in~\cite{Wau15}.

For heterogeneous acoustic, elastic and electromagnetic waves, the space-time discontinuous Petrov--Galerkin formulation of~\cite[Section~2]{EW19} assumes time-independent positive coefficients, a skew-symmetric spatial operator satisfying a surjectivity condition and zero initial data. The acoustic problem in~\cite[Theorems~5.10 and~5.16]{BH21} admits independent $L^2$ forcing, initial and characteristic boundary data, with a reflection coefficient satisfying $\norm{r}_{L^\infty}<1$. On domains with $C^1$ boundary and Lipschitz unit normal, density in a graph norm controlling the incoming and initial traces follows there from~\cite[Theorem~8]{Rau85}. In Section~\ref{subsec:mixed-scalar-vector} we allow separate pressure, normal-flux and absorbing patches on a polyhedron.

For gradient and divergence, the treatment of Neumann data in~\cite[Sections~12.3--12.4]{STW22} uses a normal-trace extension. The upwind discontinuous Galerkin argument in~\cite[Remark~9]{CDW23} extends to nonzero boundary data whenever a field attains the prescribed traces with square-integrable residual. Theorem~\ref{thm:boundary-range-and-norm} gives a criterion for the existence of such a field with arbitrary forcing and initial value.

The authors of~\cite{FLSU26} construct trial spaces by completion in a residual norm. We define our trial space by the weak equation and its traces, and prove that regular fields are dense in it. Under the assumptions of Section~\ref{subsec:boundary-graph-density} this approximation also converges in the prescribed boundary norm.

\subsection{Organization}\label{subsec:organization}
Sections~\ref{sec:spatial-graph-spaces}--\ref{sec:conforming-least-squares} contain the analysis and least-squares approximation. We use the mixed boundary conditions of Section~\ref{sec:applications} in the heated channel experiment of Section~\ref{sec:channel-approximation}. Appendix~\ref{sec:integration-by-parts} proves the time integration-by-parts formula.

\subsection{Notation}\label{subsec:notation}
All spaces are real. For normed linear spaces $E$ and $F$, we denote the continuous dual of $E$ by $E'$ and the space of bounded linear operators from $E$ to $F$ by $\cL(E,F)$. We write $\cL(E)=\cL(E,E)$. An isomorphism is a bounded linear bijection with bounded inverse.

We denote the action of $\ell\in E'$ on $e\in E$ by $\pair{\ell}{e}_{E',E}$. In a Hilbert space $H$ we write $(\cdot,\cdot)_H$ for the inner product and $\norm{\cdot}_H$ for the norm. We omit subscripts when the spaces are clear. The arrow $\hookrightarrow$ denotes a continuous embedding. For Hilbert spaces $E\hookrightarrow H$ with $E$ dense in $H$, we identify $H$ with $H'$ and use $H$ as pivot in the Gelfand triple
\[
    E\hookrightarrow H\hookrightarrow E',\qquad
    \pair{h}{e}_{E',E}=(h,e)_H\quad(h\in H,\ e\in E).
\]

For operators on $H$, $A\subset C$ means that $C$ extends $A$, possibly with equality. We use $C^\ast$ for the Hilbert adjoint of $C$ and $L^\dagger$ for the formal adjoint of $L$. A densely defined $C$ is skew-symmetric if $C\subset -C^\ast$ and skew-selfadjoint if $C=-C^\ast$.

We use Bochner spaces and weak time derivatives. Set $\cD(J;F)=C_c^\infty(J;F)$ and $\cD(J)=C_c^\infty(J)$. We denote $F$-valued distributions on $J$ by $\cD'(J;F)$. Functions in $C^\infty(\overline D)$ extend smoothly to a neighbourhood of $\overline D$. On a domain or boundary patch $D$, $(\cdot,\cdot)_D$ and $\norm{\cdot}_D$ refer to $L^2(D)$, also for vector fields. We set $(U,Z)_J=\int_J(U(t),Z(t))_H\dt$.

Squared product and intersection norms are sums of squared norms. For $a,b\geq0$ we write $a\lesssim b$ if $a\leq Cb$ with $C$ independent of the fields and discretization parameters, and $a\simeq b$ if both $a\lesssim b$ and $b\lesssim a$.

\section{Spatial framework and graph spaces}
\label{sec:spatial-graph-spaces}
To impose a spatial boundary condition on a field for which only $M\pt U+KU$ is square-integrable, we first determine the boundary condition on the tests.

\subsection{Equation and standing assumptions}
\label{subsec:standing-assumptions}
Let $H$ be a real separable Hilbert space, $T>0$ and $J=(0,T)$.

We regard the spatial operator $K\colon W=\dom K\subset H\to H$ as an unbounded linear operator on $H$. Thus $W$ may be a proper subspace of $H$ and we do not assume a bound for $\norm{Ku}_H$ in terms of $\norm{u}_H$. With the graph norm
\[
    \norm{u}_W^2\coloneqq\norm{u}_H^2+\norm{Ku}_H^2
\]
we have $\norm{Ku}_H\leq\norm{u}_W$, so $K\in\cL(W,H)$.

A linear subspace $V\subset W$ specifies the homogeneous boundary condition. The restriction $B=K|_V$ is the spatial operator with this condition, also called a realization of $K$. For regular fields the problem with homogeneous spatial boundary conditions is
\[
    M\pt U + KU + NU = f, \qquad
    U(t) \in V \ \text{a.e.} \qquad
    U(0) = U_0.
\]
Set
\[
    \Xreg \coloneqq H^1(J; H) \cap L^2(J; W), \quad
    \Xregzero \coloneqq H^1(J; H) \cap L^2(J; V).
\]
The superscript $\mathrm{reg}$ indicates that $\pt U$ and $KU$ are separately square-integrable. The subscript $0$ refers to the spatial condition and leaves $U(0)$ free.

\begin{definition}[Hilbert adjoint]\label{def:hilbert-adjoint}
Let $C\colon\dom C\subset H\to H$ be a densely defined linear operator. A vector $z\in H$ belongs to $\dom C^\ast$ if there exists an $h\in H$ such that
\[
    (Cu,z)_H=(u,h)_H\qquad\text{for all }u\in\dom C .
\]
The \emph{Hilbert adjoint} of $C$ is the operator
\[
    C^\ast\colon\dom C^\ast\subset H\to H,\qquad z\longmapsto h .
\]
\end{definition}
If $h_1$ and $h_2$ both satisfy the identity, then $h_1-h_2$ is orthogonal to $\dom C$. Density gives $h_1=h_2$. We do not require $C$ to be bounded on $H$.

\begin{lemma}[Hilbert adjoint and double adjoint]\label{lem:hilbert-adjoint}
Let $C\colon\dom C\subset H\to H$ be a densely defined linear operator, possibly unbounded.
\begin{enumerate}[label=\textup{(\roman*)},leftmargin=*]
\item The adjoint $C^\ast$ is closed.
\item If $C$ is closed, then $\dom C^\ast$ is dense in $H$ and $C^{\ast\ast}=C$.
\end{enumerate}
\end{lemma}
\begin{proof}
See~\cite[Section~2.6 and Theorem~3.24]{Bre11}.
\end{proof}

\begin{assumption}[Standing setting]\label{ass:realization-and-coefficients}
Throughout Sections~\ref{sec:spatial-graph-spaces}--\ref{sec:conforming-least-squares} we make the following assumptions.
\begin{enumerate}[label=\textup{(\roman*)},ref=\textup{(\roman*)}]
\item\label{itm:maximal-spatial-domain}
The operator $K$ is closed and densely defined, and $V$ is a closed subspace of $W$ in the graph norm. Write $E\coloneqq\dom K^\ast$. We require
\[
    E \subset V \subset W, \qquad
    K^\ast e = -Ke \quad (e\in E).
\]
\item By \ref{itm:maximal-spatial-domain} and Lemma~\ref{lem:hilbert-adjoint}, $E$ is dense in $H$. Hence $B=K|_V$ is densely defined. We require
\begin{equation}\label{eq:spatial-energy-signs}
    (Bv, v)_H \geq 0 \quad (v \in V), \qquad
    (B^\ast z, z)_H \geq 0 \quad (z \in \dom B^\ast).
\end{equation}

\item For some $0<\underline m\leq\overline m<\infty$, the coefficient $M$ satisfies
\[
\begin{gathered}
    M \in W^{1, \infty}(J; \cL(H)), \qquad
    M(t) = M(t)^\ast, \\
    \underline{m} \norm{v}_H^2 \leq (M(t)v, v)_H \leq \overline{m} \norm{v}_H^2
    \qquad (v \in H, \ t \in [0,T]).
\end{gathered}
\]
\item The operators $N(t)\in\cL(H)$ are such that $t\mapsto N(t)v$ is strongly measurable for each $v\in H$, and
\[
    n_\ast \coloneqq \esssup_{t \in J} \norm{N(t)}_{\cL(H)} < \infty.
\]
\end{enumerate}
\end{assumption}

Although we call $K$ the spatial operator, the assumptions do not require a spatial interpretation of $K$.

\begin{corollary}[The maximal spatial operator]\label{cor:maximal-spatial-operator}
Under Assumption~\ref{ass:realization-and-coefficients}\,\ref{itm:maximal-spatial-domain}, the spaces $E,V,W$ are separable Hilbert spaces, continuously and densely embedded in $H$. The operator $K|_E$ is skew-symmetric, $K=-(K|_E)^\ast$ and, for $u,h\in H$,
\begin{equation}\label{eq:maximal-spatial-operator}
    u\in W\ \text{and}\ Ku=h
    \quad\Longleftrightarrow\quad
    (h,e)_H=-(u,Ke)_H\quad(e\in E).
\end{equation}
\end{corollary}
\begin{proof}
Since $K$ is closed, its graph $\mathcal{G}(K)$ is a closed linear subspace of the separable Hilbert space $H\times H$ and is therefore itself a separable Hilbert space. Equipped with the graph inner product
\[
    (u,v)_W\coloneqq (u,v)_H+(Ku,Kv)_H,
\]
the space $W$ is isometrically isomorphic to $\mathcal{G}(K)$ via
$u\mapsto(u,Ku)$. Hence $W$ is a separable Hilbert space. For $e\in E$ the assumption $K^\ast e=-Ke$ gives
\[
    \norm{e}_{\dom K^\ast}^2
       =\norm{e}_H^2+\norm{K^\ast e}_H^2
       =\norm{e}_H^2+\norm{Ke}_H^2=\norm{e}_W^2 .
\]
By Lemma~\ref{lem:hilbert-adjoint}, $K^\ast$ is closed, so $E$ is complete in the $W$-norm. Hence $E$ is closed in $W$, as is $V$ by assumption. All three spaces embed continuously in $H$ since $\norm{u}_H\leq\norm{u}_W$. The lemma also gives $\overline E^{\,H}=H$, so $E\subset V\subset W$ implies density of $V$ and $W$ in $H$.

For $e_1,e_2\in E$ we have
\[
    (Ke_1,e_2)_H=(e_1,K^\ast e_2)_H=-(e_1,Ke_2)_H,
\]
which proves skew-symmetry of $K|_E$. To identify its adjoint, let $u,h\in H$. Since $K^{\ast\ast}=K$ by Lemma~\ref{lem:hilbert-adjoint}, we obtain
\[
\begin{aligned}
    u\in W\ \text{and}\ Ku=h
       &\ \Longleftrightarrow\ u\in\dom K^{\ast\ast},\ K^{\ast\ast}u=h\\
       &\ \Longleftrightarrow\ (K^\ast e,u)_H=(e,h)_H\quad(e\in E)\\
       &\ \Longleftrightarrow\ (Ke,u)_H=(e,-h)_H\quad(e\in E)\\
       &\ \Longleftrightarrow\ u\in\dom (K|_E)^\ast,\ (K|_E)^\ast u=-h .
\end{aligned}
\]
By symmetry of the inner product the third line gives~\eqref{eq:maximal-spatial-operator}. The first and last lines give $K=-(K|_E)^\ast$. In this calculation $e$ ranges over $\dom K^\ast=E$, whereas the identity determines whether $u$ belongs to $\dom K^{\ast\ast}=W$.
\end{proof}

\Needspace{10\baselineskip}
\begin{remark}[Spatial spaces for the wave equation]\label{rem:wave-operator}
For~\eqref{eq:wave-introduction} we have $M=I$, $N=0$ and $K(v,\sigma)=(-\divv\sigma,-\nabla v)$. The spaces in Assumption~\ref{ass:realization-and-coefficients}\,\ref{itm:maximal-spatial-domain} are
\[
\begin{gathered}
    H = L^2(\Omega)   \times L^2(\Omega)^d, \quad
    W = H^1(\Omega)   \times H(\divv;\Omega), \quad \\
    V = H_0^1(\Omega) \times H(\divv;\Omega), \quad
    E = H_0^1(\Omega) \times H_0(\divv;\Omega).
\end{gathered}
\]
Here $V$ imposes zero pressure and $H_0(\divv;\Omega)$ is the kernel of the normal trace $\gamma_n$. The graph norm of $K$ is the product norm on $W$. Thus $K$ is closed, and $W$ is dense in $H$ since it contains the smooth compactly supported fields.

We verify the expression for $E=\dom K^\ast$. By Definition~\ref{def:hilbert-adjoint}, $(w,\zeta)\in H$ belongs to $E$ if and only if there is a $(p,\tau)\in H$ such that
\[
    -(\divv\sigma,w)_\Omega-(\nabla v,\zeta)_\Omega
       =(v,p)_\Omega+(\sigma,\tau)_\Omega\qquad((v,\sigma)\in W).
\]
Testing with $(v,0)$ and $(0,\sigma)$ of compact support gives
\[
\begin{aligned}
    (v,p)_\Omega&=-(\nabla v,\zeta)_\Omega
        &&(v\in C_c^\infty(\Omega)),\\
    (\sigma,\tau)_\Omega&=-(\divv\sigma,w)_\Omega
        &&(\sigma\in C_c^\infty(\Omega)^d).
\end{aligned}
\]
Thus $\divv\zeta=p$ and $\nabla w=\tau$ in distributions, so $(w,\zeta)\in W$.

To determine the boundary conditions, write $\cT=H^{1/2}(\partial\Omega)$ and recall Green's formula
\begin{equation}\label{eq:normal-green}
    b_n(\sigma,w)\coloneqq(\divv\sigma,w)_\Omega+(\sigma,\nabla w)_\Omega
        =\pair{\gamma_n\sigma}{w|_{\partial\Omega}}_{\cT',\cT}.
\end{equation}
Substituting $p$ and $\tau$ into the adjoint identity for arbitrary $(v,\sigma)\in W$ gives
\[
    \pair{\gamma_n\zeta}{v|_{\partial\Omega}}
      +\pair{\gamma_n\sigma}{w|_{\partial\Omega}}=0.
\]
With $\sigma=0$ the trace of $v$ ranges over $\cT$, so $\gamma_n\zeta=0$. With $v=0$ the normal trace of $\sigma$ ranges over $\cT'$ by~\cite[Corollary~31.20]{EG21}, so $w|_{\partial\Omega}=0$. Conversely, these two conditions imply the adjoint identity. This proves the expression for $E$ and gives
\[
    K^\ast(w,\zeta)=(\divv\zeta,\nabla w)=-K(w,\zeta)\qquad((w,\zeta)\in E).
\]

\end{remark}

\subsection{Spatial adjoints and boundary form}
\label{subsec:spatial-adjoints}
For $u,z\in W$, define
\[
    b(u,z) \coloneqq (u,(K|_E)^\ast z)_H - (Ku,z)_H
    = -(u,Kz)_H - (Ku,z)_H.
\]
This continuous symmetric form vanishes when either argument lies in $E$. In fact, the defining identity for $K^\ast$ gives
\[
    E=\set{u \in W \colon b(u,z) = 0 \ \text{for all } z \in W}.
\]
We use this form to determine the adjoint boundary condition as in~\cite{EGC07}.

\begin{lemma}[Characterization of the spatial domains by the boundary form]\label{lem:boundary-form-domains}
The adjoint domain and action are
\begin{equation}\label{eq:adjoint-boundary-domain}
    \Vad \coloneqq \dom B^\ast = \set{z \in W \colon b(v,z) = 0 \ (v \in V)}, \qquad
    B^\ast z = -Kz.
\end{equation}
Conversely,
\begin{equation}\label{eq:primal-boundary-domain}
    V=\set{u \in W \colon b(u,z) = 0 \ (z \in \Vad)}.
\end{equation}
\end{lemma}
\begin{proof}
Let $z\in\dom B^\ast$ and $h=B^\ast z$. Testing first with $e\in E\subset V$ gives
\[
    (z,Ke)_H=(h,e)_H .
\]
By~\eqref{eq:maximal-spatial-operator}, $z\in W$ and $Kz=-h$. For $z\in W$ the remaining tests require
\[
    (Bv,z)_H-(v,-Kz)_H=-b(v,z)=0 \qquad(v\in V).
\]
This is necessary and sufficient for~\eqref{eq:adjoint-boundary-domain}. Conversely, if $u\in W$ and $b(u,z)=0$ for all $z\in\Vad$, then
\[
    (u,B^\ast z)_H=(Ku,z)_H \qquad(z\in\dom B^\ast).
\]
Since $V$ is closed in $W$, the graph of $B$ is closed in $H\times H$. Lemma~\ref{lem:hilbert-adjoint} gives $B^{\ast\ast}=B$, so $u\in V$. The reverse inclusion follows from~\eqref{eq:adjoint-boundary-domain}.
\end{proof}

\Needspace{10\baselineskip}
\begin{remark}[Boundary form for the wave equation]\label{rem:wave-domains}
With $K$ and $W$ as in Remark~\ref{rem:wave-operator}, we obtain from~\eqref{eq:normal-green}
\[
\begin{aligned}
    b((v,\sigma),(w,\zeta))
       &=(\divv\sigma,w)_\Omega+(\sigma,\nabla w)_\Omega
         +(\divv\zeta,v)_\Omega+(\zeta,\nabla v)_\Omega\\
       &=b_n(\sigma,w)+b_n(\zeta,v).
\end{aligned}
\]
For $(v,\sigma)\in V$ we have $v|_{\partial\Omega}=0$, so $b_n(\zeta,v)=0$. Thus Lemma~\ref{lem:boundary-form-domains} gives, for $(w,\zeta)\in W$,
\[
\begin{aligned}
    (w,\zeta)\in\Vad
       &\ \Longleftrightarrow\ b_n(\sigma,w)=0\quad(\sigma\in H(\divv;\Omega))\\
       &\ \Longleftrightarrow\ w|_{\partial\Omega}=0 .
\end{aligned}
\]
The normal trace of $\zeta$ is free. Consequently,
\[
    \Vad=H_0^1(\Omega)\times H(\divv;\Omega)=V,\qquad
    B^\ast(w,\zeta)=(\divv\zeta,\nabla w)=-B(w,\zeta).
\]
Both terms in~\eqref{eq:spatial-energy-signs} therefore vanish.
\end{remark}

\subsection{Evolution operator and weighted norms}
\label{subsec:distributional-evolution}
By Corollary~\ref{cor:maximal-spatial-operator} we can use $H$ as pivot for $E=\dom K^\ast$. Define $\Kd\colon H\to E'$ by
\[
    \pair{\Kd u}{e}\coloneqq (u,K^\ast e)_H = -(u,Ke)_H
    \qquad(u\in H,\ e\in E).
\]
The estimate $\abs{\pair{\Kd u}{e}}\leq\norm{u}_H\norm{e}_W$ gives boundedness. By the pivot convention, $\Kd u$ belongs to $H$ precisely when $\pair{\Kd u}{e}=(h,e)_H$ for some $h\in H$ and all $e\in E$. Thus~\eqref{eq:maximal-spatial-operator} gives
\[
    \Kd u \in H \ \Longleftrightarrow \ u \in W, \qquad
    \Kd u = Ku \quad (u \in W).
\]
Accordingly, for $U\in L^2(J; H)$,
\begin{equation}\label{eq:spatial-graph-regularity}
    \Kd U \in L^2(J;H)\ \Longleftrightarrow \ U \in L^2(J; W).
\end{equation}
If $\Kd U\in L^2(J;H)$, the pair $(U,\Kd U)$ belongs to $L^2(J;H\times H)$ and takes values in the closed graph of $K$ almost everywhere. This graph is isometric to $W$.

Define the evolution operator by
\begin{equation}\label{eq:distributional-evolution}
    LU \coloneqq \pt (MU) + \Kd U + (N - \pt M) U \quad \text{in } \cD'(J; E').
\end{equation}
For $\varphi\in\cD(J;E)$, the distributional pairing in time, with values paired in $E',E$, reads
\begin{equation}\label{eq:interior-test-identity}
    \pair{LU}{\varphi} = -(MU, \pt \varphi)_J - (U, K\varphi)_J + ((N - \pt M)U, \varphi)_J.
\end{equation}
No action of $M$ on $E'$ is needed. On $\Xreg$, the product rule gives
\[
    LU = M\pt U + KU + NU.
\]

Write $L^2_M$ and $L^2_{M^{-1}}$ for $L^2(J;H)$ with the following weighted norms, and use $M(t)$ for the weight at a fixed time
\[
    \norm{U}_{L^2_M}^2 = (MU, U)_J, \quad
    \norm{f}_{L^2_{M^{-1}}}^2 = (M^{-1}f, f)_J, \quad
    \norm{h}_{M(t)}^2 = (M(t)h, h)_H.
\]
We use the inner products induced by these weights and write $H_{M(t)}$ for $H$ equipped with $\norm{\cdot}_{M(t)}$. In particular,
\[
    |(U,f)_J| \leq \norm{U}_{L^2_M} \norm{f}_{L^2_{M^{-1}}}.
\]
For smooth $E$-valued fields compactly supported in $J$,
\[
    (M\pt U,Z)_J=-(U,\pt(MZ))_J,\qquad
    (KU,Z)_J=-(U,KZ)_J.
\]
Thus $(LU,Z)_J=(U,L^\dagger Z)_J$, with formal adjoint expression
\[
    L^\dagger Z = -\pt(MZ) - \Kd Z + N^\ast Z
    = -LZ + (N + N^\ast - \pt M)Z.
\]
Since $N + N^\ast - \pt M$ is bounded, $L^\dagger Z \in L^2(J;H)$ if and only if $LZ \in L^2(J;H)$ for $Z \in L^2(J;H)$. Section~\ref{subsec:adjoint-uniqueness} identifies $L^\dagger$ with a Hilbert adjoint on its domain.

\subsection{Graph spaces, initial trace and weak boundary conditions}
\label{subsec:trace-and-boundary}
Set
\[
    \widetilde{X} \coloneqq \set{U \in L^2(J; H) \colon LU \in L^2(J; H)}, \qquad
    \norm{U}_{\widetilde{X}}^2 \coloneqq \norm{U}_{L^2_M}^2 + \norm{LU}_{L^2_{M^{-1}}}^2.
\]
For $U \in \widetilde{X}$, the distributional identity defining $L$ gives $MU \in H^1(J; E')$, so its continuous $E'$-valued representative defines $\mu_t U \coloneqq (MU)(t)$. We restrict to fields for which $\mu_0 U$ is represented by an element of $H$. Applying $M(0)^{-1}$ to this element defines the initial state of $U$. Thus
\[
    X \coloneqq \set{U \in \widetilde{X} \colon \mu_0 U \in H},\quad
    \gamma_0 U \coloneqq M(0)^{-1} \mu_0 U, \quad
    \norm{U}_X^2 \coloneqq \norm{U}_{\widetilde{X}}^2 + \norm{\gamma_0 U}_{M(0)}^2.
\]
For regular fields, $\gamma_0 U = U(0)$. For weak solutions with homogeneous spatial boundary conditions, Proposition~\ref{prop:strong-continuity-and-energy} will prove that $U(t) \to \gamma_0 U$ in $H$ as $t \downarrow 0$.

\begin{proposition}[Completeness and traces]\label{prop:graph-completeness-and-traces}
The spaces $\widetilde{X}$ and $X$ are Hilbert, $\gamma_0 \colon X \to H$ is bounded, and
\begin{equation}\label{eq:weighted-time-regularity}
    \norm{MU}_{H^1(J; E')} \lesssim \norm{U}_{\widetilde{X}}.
\end{equation}
\end{proposition}
\begin{proof}
If $U_j \to U$ and $LU_j \to f$ in $L^2(J; H)$, passing to the limit in~\eqref{eq:interior-test-identity} gives $LU = f$. This proves completeness of $\widetilde{X}$. The identity $\pt (MU) = LU - \Kd U - (N - \pt M)U$ gives \eqref{eq:weighted-time-regularity}. For an $X$-Cauchy sequence, let $U_j \to U$ in $\widetilde{X}$ and $\gamma_0 U_j \to \uin$ in $H$. The embedding $H^1(J;E')\hookrightarrow C([0,T];E')$ and~\eqref{eq:weighted-time-regularity} give $\mu_0 U_j \to \mu_0 U$ in $E'$, while $\mu_0 U_j = M(0) \gamma_0 U_j \to M(0) \uin$. Hence $U \in X$, $\gamma_0 U = \uin$, and convergence holds in $X$. Boundedness of $\gamma_0$ follows from $\underline{m} \norm{\gamma_0 U}_H^2 \leq \norm{\gamma_0 U}_{M(0)}^2 \leq \norm{U}_X^2$.
\end{proof}

To extend the homogeneous spatial condition to $X$, we use the characterization of $V$ in Lemma~\ref{lem:boundary-form-domains} and introduce the regular adjoint test space
\[
    \Yar\coloneqq
    \set{Z \in H^1(J;H) \cap L^2(J;\Vad) \colon Z(T) = 0},
\]
with the intersection norm. Section~\ref{subsec:adjoint-uniqueness} identifies this space as the regular part of an adjoint domain.

Let $U\in\Xreg$ and $Z\in\Yar$. Integrating the time
derivative in $(U,L^\dagger Z)_J$ by parts and using the
self-adjointness of $M(t)$ and $Z(T)=0$, we obtain
\[
    -(U,\pt(MZ))_J
    = (M\pt U,Z)_J + (M(0)U(0),Z(0))_H.
\]
Subtracting $(LU,Z)_J$ from $(U,L^\dagger Z)_J$, the terms
involving $\pt U$ and $N$ cancel. By definition of the spatial
boundary form $b$, we thus obtain
\begin{equation}\label{eq:space-time-integration-by-parts}
    (U,L^\dagger Z)_J - (LU,Z)_J
    = (M(0)U(0),Z(0))_H + \int_J b(U,Z) \dt.
\end{equation}
For $U\in X$ we may no longer evaluate $b(U(t),Z(t))$ since $U(t)$ need not belong to $W$. The other terms in~\eqref{eq:space-time-integration-by-parts} remain well defined with $\gamma_0 U$ in place of $U(0)$. We therefore set, for $U\in X$ and $Z\in\Yar$,
\begin{equation}\label{eq:weak-boundary-functional}
    \pair{D_\partial U}{Z}
    \coloneqq
    (U,L^\dagger Z)_J - (LU,Z)_J - (M(0)\gamma_0 U, Z(0))_H.
\end{equation}
We impose the homogeneous spatial condition on the weak graph by setting
\begin{equation}\label{eq:weak-homogeneous-boundary}
    X_0 \coloneqq \ker D_\partial
    = \set{U \in X \colon \pair{D_\partial U}{Z}=0 \ (Z \in \Yar)}.
\end{equation}
The map $D_\partial \colon X \to (\Yar)'$ is bounded, hence $X_0$ is a closed Hilbert subspace of $X$.

\begin{proposition}[Agreement with regular boundary conditions]\label{prop:regular-boundary-agreement}
One has
\[
    \Xreg \cap X_0 = \Xregzero.
\]
\end{proposition}
\begin{proof}
For $U \in \Xreg$, formulas~\eqref{eq:space-time-integration-by-parts} and~\eqref{eq:weak-boundary-functional} give $\pair{D_\partial U}{Z}=\int_J b(U,Z)\dt$. This vanishes for $U\in\Xregzero$ since $b(V,\Vad)=0$. Conversely, let $U\in\Xreg\cap X_0$. Testing with $Z=\eta z$ for $\eta\in\cD(J)$ gives $b(U(t),z)=0$ almost everywhere for each $z\in\Vad$. First take $z$ in a countable dense subset of $\Vad$ to obtain one exceptional null set. Continuity then gives the identity for all $z\in\Vad$, so Lemma~\ref{lem:boundary-form-domains} yields $U(t)\in V$ almost everywhere.
\end{proof}

\section{Homogeneous boundary problem}
\label{sec:homogeneous-boundary}
Define the forcing and initial data space and its data map by
\[
    \cF \coloneqq L^2_{M^{-1}} \times H_{M(0)},\qquad
    AU \coloneqq (LU, \gamma_0 U).
\]
Then $A \colon X \to \cF$ is bounded, and $\norm{U}_X^2 = \norm{U}_{L^2_M}^2 + \norm{AU}_{\cF}^2$.
\begin{theorem}[Well-posedness with homogeneous spatial boundary conditions]\label{thm:homogeneous-isomorphism}
The restriction $A|_{X_0} \colon X_0 \to \cF$ is an isomorphism. Denote its inverse by $S_0 = (A|_{X_0})^{-1}$. Every $U \in X_0$ has a unique representative in $C([0,T];H)$ with $U(0) = \gamma_0 U$, and
\[
    \norm{U}_X^2 \simeq \norm{AU}_{\cF}^2
    = \norm{LU}_{L^2_{M^{-1}}}^2 + \norm{\gamma_0 U}_{M(0)}^2, \qquad
    \norm{U}_{C([0,T];H)} \lesssim \norm{AU}_{\cF}.
\]
The constants depend only on $T$ and the coefficient bounds in Assumption~\ref{ass:realization-and-coefficients}.
\end{theorem}

\subsection{Time regularization}
\label{subsec:time-regularization}
We first express the homogeneous spatial condition using fixed tests from $\Vad$, with $H$ as pivot. The resulting identity shows that the backward averages take values in $V = \dom B^{\ast\ast}$ even though the original field need not belong to $L^2(J;V)$.

\begin{lemma}[Weak evolution characterization]\label{lem:weak-evolution}
For $U \in X$, set $\uin=\gamma_0 U$ and $R=LU - (N - \pt M)U$. Then $U \in X_0$ if and only if $MU \in H^1(J;(\Vad)')$ and
\begin{equation}\label{eq:weak-evolution-trace}
\begin{gathered}
    \pair{\pt(MU)(t)}{z} + (U(t), B^\ast z)_H
    = (R(t),z)_H \quad(z \in \Vad), \\
    (MU)(0) = M(0) \uin \quad\text{in }(\Vad)'.
\end{gathered}
\end{equation}
The first identity holds almost everywhere on $J$.
\end{lemma}

\begin{proof}
Let $U \in X_0$. For $z \in \Vad$ and $\eta \in C^\infty([0,T])$ with $\eta(T) = 0$, testing $D_\partial U = 0$ with $Z(t) = \eta(t)z \in \Yar$ gives
\[
    - (MU,(\pt \eta) z)_J
    = (R, \eta z)_J - (U,\eta B^\ast z)_J + \eta(0)(M(0) \uin,z)_H.
\]
Since $\norm{z}_H, \norm{B^\ast z}_H \leq \norm{z}_W$, the volume terms define an $L^2(J;(\Vad)')$ weak derivative. Taking $\eta \in \cD(J)$ therefore proves the asserted regularity and evolution identity. Integration by parts, now with $\eta(0)=1$, gives the initial identity.

Conversely, for $Z \in \Yar$, \eqref{eq:weak-evolution-trace} and Lemma~\ref{lem:one-sided-integration-by-parts}, applied to $u = Z$ and $v = MU$ in the triple $\Vad \hookrightarrow H  \hookrightarrow (\Vad)'$, give
\[
    (U,L^\dagger Z)_J - (LU,Z)_J
    = (M(0)\uin,Z(0))_H.
\]
Thus $D_\partial U = 0$ and $U \in X_0$.
\end{proof}

We now regularize fields by backward time averaging. Tildes denote zero extension from $J$ to $\R$, while $M_{\mathrm{ext}}$ extends $M$ constantly by its endpoint values, so $\pt M_{\mathrm{ext}}=\widetilde{\pt M}$ almost everywhere. For $0<\varepsilon<T$, set
\[
    U^\varepsilon(t)
    = \frac{1}{\varepsilon} \int_0^\varepsilon \widetilde{U}(t - h) \dd h, \qquad
    k_\varepsilon(t)
    = \frac{1}{\varepsilon} \mathbf{1}_{(0,\varepsilon)}(t).
\]

\begin{lemma}[Time averaging]\label{lem:backward-time-averaging}
Let $U \in X$. Then $U^\varepsilon \in \Xreg$, $U^\varepsilon(0) = 0$, and
\begin{equation}\label{eq:averaged-residual}
    LU^\varepsilon =
    (LU)^\varepsilon + k_\varepsilon M(0)\gamma_0 U + r_\varepsilon, \qquad
    r_\varepsilon \longrightarrow 0 \quad\text{in } L^2(J;H).
\end{equation}
Moreover, $\norm{U^\varepsilon}_{L^2(J;H)} \leq \norm{U}_{L^2(J;H)}$ and $U^\varepsilon\to U$ in $L^2(J;H)$. If $\gamma_0 U = 0$, convergence holds in $X$. If $U \in X_0$, then $U^\varepsilon \in \Xregzero$.
\end{lemma}
\begin{proof}
Put $\uin = \gamma_0 U$ and $\omega_U(\varepsilon) = \sup_{|h| \leq \varepsilon} \norm{\widetilde{U}(\cdot - h) - \widetilde{U}}_{L^2(\R;H)}$. Jensen's inequality and continuity of translations in $L^2(\R;H)$ give
\[
    \norm{U^\varepsilon}_{L^2(J;H)} \leq \norm{U}_{L^2(J;H)}, \qquad
    \norm{U^\varepsilon - U}_{L^2(J;H)} \leq \omega_U(\varepsilon) \longrightarrow 0.
\]
Using a primitive of $\widetilde{U}$ gives
\begin{equation}\label{eq:backward-average-derivative}
    \pt U^\varepsilon(t)
    = \frac{U(t) - \widetilde{U}(t - \varepsilon)}{\varepsilon} \quad\text{for a.e. } t \in J, \quad
    \norm{\pt U^\varepsilon}_{L^2(J;H)}
    \leq \frac{2}{\varepsilon}
    \norm{U}_{L^2(J;H)}.
\end{equation}
Thus $U^\varepsilon \in H^1(J;H)$ and $U^\varepsilon(0) = 0$.

\emph{The averaged equation.}
Set $P = MU \in H^1(J;E')$. The derivative formula~\eqref{eq:backward-average-derivative} and the fundamental theorem of calculus give
\[
    \pt(P^\varepsilon)(t)
    = \frac{P(t) - \widetilde{P}(t - \varepsilon)}{\varepsilon}
    = (\pt P)^\varepsilon(t) + k_\varepsilon(t)P(0)
\]
in $E'$ for almost every $t \in J$. The second equality follows by integrating $\pt P$ over $(\max\{0,t-\varepsilon\},t)$. The initial-value term occurs when $t < \varepsilon$. Since $P(0) = M(0)\uin$ and the bounded operator $\Kd \colon H \to E'$ commutes with averaging, averaging~\eqref{eq:distributional-evolution} gives
\begin{equation}\label{eq:averaged-evolution}
    \pt((MU)^\varepsilon) + \Kd U^\varepsilon
    = (LU)^\varepsilon + k_\varepsilon M(0)\uin
    - (NU)^\varepsilon + ((\pt M)U)^\varepsilon
\end{equation}
in $L^2(J;E')$. For fixed $\varepsilon$, formula~\eqref{eq:backward-average-derivative} applied to $P \in L^2(J;H)$ gives $\pt(P^\varepsilon) \in L^2(J;H)$. The right-hand side of~\eqref{eq:averaged-evolution} also belongs to $L^2(J;H)$, so $\Kd U^\varepsilon \in L^2(J;H)$. By~\eqref{eq:spatial-graph-regularity}, $U^\varepsilon \in L^2(J;W)$. Hence $U^\varepsilon \in \Xreg$, and~\eqref{eq:averaged-evolution} holds in $L^2(J;H)$ with $\Kd U^\varepsilon=KU^\varepsilon$.

\emph{Coefficient corrections.}
To obtain $LU^\varepsilon$, compare $M\pt U^\varepsilon$ and $\pt(P^\varepsilon)$. Formula~\eqref{eq:backward-average-derivative} gives
\[
\begin{aligned}
    M(t)\pt U^\varepsilon(t)- \pt(P^\varepsilon)(t)
    &= \frac{M_{\mathrm{ext}}(t - \varepsilon) - M(t)}{\varepsilon} \widetilde{U}(t - \varepsilon), \\
    M(t) - M_{\mathrm{ext}}(t - \varepsilon)
    &= \int_0^\varepsilon \pt M_{\mathrm{ext}}(t - h) \dd h.
\end{aligned}
\]
Substitution into~\eqref{eq:averaged-evolution} yields
\eqref{eq:averaged-residual} in $L^2(J;H)$, with
$r_\varepsilon = R_\varepsilon^M U + R_\varepsilon^N U$, where
\[
\begin{aligned}
    (R_\varepsilon^M U)(t)
    &= \frac{1}{\varepsilon}\int_0^\varepsilon \pt M_{\mathrm{ext}}(t - h) \left[\widetilde{U}(t - h)- \widetilde{U}(t - \varepsilon) \right] \dd h, \\
    (R_\varepsilon^N U)(t)
    &= N(t)U^\varepsilon(t) - (NU)^\varepsilon(t).
\end{aligned}
\]

Put $m_\ast = \norm{\pt M}_{L^\infty(J;\cL(H))}$. The integral triangle inequality and translation invariance give
\[
    \norm{R_\varepsilon^M U}_{L^2(J;H)}
    \leq \frac{m_\ast}{\varepsilon} \int_0^\varepsilon \norm{\widetilde{U}(\cdot - h) - \widetilde{U}(\cdot - \varepsilon)}_{L^2(\R;H)} \dd h
    \leq m_\ast \omega_U(\varepsilon).
\]
Also,
\[
    \norm{R_\varepsilon^N U}_{L^2(J;H)}
    \leq n_\ast \norm{U^\varepsilon - U}_{L^2(J;H)} + \norm{(NU)^\varepsilon - NU}_{L^2(J;H)}
    \longrightarrow 0.
\]
Thus $r_\varepsilon \to 0$ in $L^2(J;H)$. Only boundedness and measurability of $N$ are needed.

\emph{The boundary condition.}
Let $U\in X_0$ and $z\in\Vad$. Average~\eqref{eq:weak-evolution-trace} and subtract~\eqref{eq:averaged-evolution} tested with $z$. The time derivatives cancel. Since Lemma~\ref{lem:weak-evolution} identifies the initial trace on all of $\Vad$, both initial terms equal $k_\varepsilon(t)(M(0)\uin,z)_H$. We are left with
\[
    (U^\varepsilon(t), B^\ast z)_H
    = (KU^\varepsilon(t), z)_H \quad\text{for a.e. } t \in J.
\]
A countable set dense in $\Vad$ in the graph norm gives a common exceptional null set. The defining identity for $B^{\ast\ast}$ then yields $U^\varepsilon(t) \in \dom B^{\ast\ast} = V$ almost everywhere. Since $V$ is closed in $W$, this proves $U^\varepsilon \in \Xregzero$.

Finally, if $\uin = 0$, \eqref{eq:averaged-residual} gives $LU^\varepsilon \to LU$ in $L^2(J;H)$. Together with $U^\varepsilon \to U$ in $L^2(J;H)$ and $\gamma_0 U^\varepsilon = \gamma_0 U = 0$, this proves convergence in $X$.
\end{proof}

\subsection{Energy estimates and strong time continuity}
\label{subsec:energy-and-continuity}
We use $\frac{1}{2}\norm{u}_{M(t)}^2$ as the energy of a state $u \in H$ at time $t$. The energy estimates below bound the solution in the corresponding weighted norm in terms of the forcing and initial value.

For $\Phi \in \Xregzero$, taking the inner product of $(L\Phi)(t)$ with $\Phi(t)$ and applying the product rule gives
\begin{equation}\label{eq:regular-energy-identity}
    \frac{1}{2} \pt \norm{\Phi(t)}_{M(t)}^2
    + (B\Phi(t),\Phi(t))_H
    = ((L\Phi)(t),\Phi(t))_H
    + \frac{1}{2} (\Qe(t)\Phi(t),\Phi(t))_H
\end{equation}
for almost every $t \in J$, where $\Qe = \pt M - N - N^\ast$ collects the coefficient contribution to the energy balance.

The sign conditions~\eqref{eq:spatial-energy-signs} permit spatial dissipation. The nonnegative term $(B\Phi(t),\Phi(t))_H$ can remove energy but cannot supply it. We call the homogeneous spatial condition conservative when $B^\ast = -B$, equivalently $V = \Vad$. Then $(Bv,v)_H = 0$ for every $v \in V$. This concerns only the spatial contribution. For $L\Phi = 0$, the energy is nonincreasing if $\Qe \leq 0$. It is constant if $\Qe = 0$ and the spatial condition is conservative.

To bound the coefficient contribution, choose a nonnegative $\cgr \in L^\infty(J)$ satisfying
\begin{equation}\label{eq:energy-growth-bound}
    (\Qe(t)h,h)_H
    \leq \cgr(t)\norm{h}_{M(t)}^2
    \quad(h \in H,\ \text{a.e. } t \in J),
\end{equation}
and set
\[
    \Lambda(t,s)
    = \exp\left[\frac{1}{2} \int_s^t \cgr(q) \dd q\right],
    \qquad 0 \leq s \leq t \leq T.
\]
A choice depending only on the coefficient bounds is
\[
    \overline{\cgr}
    = \frac{\norm{\pt M}_{L^\infty(J;\cL(H))} + 2n_\ast}{\underline{m}}.
\]
If $\Qe \leq 0$, one may instead take $\cgr = 0$, so $\Lambda(t,s) = 1$.

For a continuous field, write $\norm{U}_{C_M} = \sup_{t \in [0,T]}\norm{U(t)}_{M(t)}$. This is an equivalent norm on $C([0,T];H)$.

\begin{proposition}[Strong time continuity and forward energy estimates]
\label{prop:strong-continuity-and-energy}
There is a continuous embedding $X_0 \hookrightarrow C([0,T];H)$. For $U \in X_0$, its continuous representative satisfies $M(t)U(t) = \mu_t U$ for every $t \in [0,T]$ and $U(0) = \gamma_0 U$. Set $r(t) = \norm{(LU)(t)}_{M(t)^{-1}}$ and $\rho(t) = \norm{U(t)}_{M(t)}$. For $0 \leq s \leq t \leq T$,
\begin{equation}\label{eq:forward-energy-bound}
    \rho(t)
    \leq \Lambda(t,s)\rho(s)
    + \int_s^t \Lambda(t,q)r(q) \dd q.
\end{equation}
The restriction $s \leq t$ reflects the direction of the spatial energy inequality.
\end{proposition}

\begin{proof}
\emph{Regular fields.}
For $\Phi \in \Xregzero$, the spatial term in~\eqref{eq:regular-energy-identity} is nonnegative by~\eqref{eq:spatial-energy-signs}. Using~\eqref{eq:energy-growth-bound} and weighted Cauchy--Schwarz, with $r(t) = \norm{(L\Phi)(t)}_{M(t)^{-1}}$, gives
\[
    \rho_\nu(t)
    = \left(\norm{\Phi(t)}_{M(t)}^2 + \nu^2\right)^{1/2}, \qquad
    \pt \rho_\nu(t)
    \leq r(t) + \frac{1}{2} \cgr(t)\rho_\nu(t)
\]
for $\nu > 0$ and almost every $t \in J$. Multiplying by the integrating factor $\Lambda(t,0)^{-1}$ and integrating from $s$ to $t$, then letting $\nu \downarrow 0$, proves~\eqref{eq:forward-energy-bound} for regular fields.

\emph{Approximation up to both endpoints.}
For convergence in the energy estimate it suffices to approximate $LU$ in $L^1(J;H)$. This is useful since the initial-value term in~\eqref{eq:averaged-residual} contains $k_\varepsilon$, whose $L^1(J)$ norm is one for every $\varepsilon$.

Fix $U\in X_0$ and put $\uin=\gamma_0 U$. Regard $a\in E$ as a constant field and set
\[
    \Phi_a^\varepsilon=a+(U-a)^\varepsilon.
\]
By Lemma~\ref{lem:backward-time-averaging}, $\Phi_a^\varepsilon\in\Xregzero$, $\Phi_a^\varepsilon(0)=a$ and $\Phi_a^\varepsilon\to U$ in $L^2(J;H)$ for fixed $a$. Applying~\eqref{eq:averaged-residual} to $U-a$ gives
\[
    L\Phi_a^\varepsilon-LU
    = \big(L(U-a)\big)^\varepsilon-L(U-a)
      +r_\varepsilon(U-a)+k_\varepsilon M(0)(\uin-a).
\]
The first difference and the remainder converge to zero in $L^2(J;H)$, hence also in $L^1(J;H)$. It follows that
\[
    \limsup_{\varepsilon\downarrow0}
    \norm{L\Phi_a^\varepsilon-LU}_{L^1(J;H)}
    \leq \norm{M(0)(\uin-a)}_H .
\]
Choose $a_j\in E$ with $a_j\to\uin$ in $H$. For each $j$ choose $\varepsilon_j>0$ small enough that $\Phi_j=\Phi_{a_j}^{\varepsilon_j}$ satisfies
\[
    \norm{\Phi_j-U}_{L^2(J;H)}
    +\norm{L\Phi_j-LU}_{L^1(J;H)}
    \leq \frac{1}{j}+\norm{M(0)(\uin-a_j)}_H.
\]
Estimate~\eqref{eq:forward-energy-bound} for $\Phi_j-\Phi_k$ with $s=0$ gives
\[
    \norm{\Phi_j-\Phi_k}_{C_M}
    \lesssim \norm{a_j-a_k}_H + \norm{L\Phi_j-L\Phi_k}_{L^1(J;H)}.
\]
Hence $\Phi_j$ converges uniformly in $H$. The limit represents $U$ and has initial value $\uin$. The continuous $E'$-valued functions $MU$ and $\mu_{\cdot}U$ agree almost everywhere and therefore everywhere.

Finally,
\[
    \int_J \abs{\norm{(L\Phi_j)(q)}_{M(q)^{-1}}-r(q)}\,\dd q
    \leq \underline{m}^{-1/2}\norm{L\Phi_j-LU}_{L^1(J;H)} \longrightarrow 0.
\]
We may now pass to the limit in~\eqref{eq:forward-energy-bound} for $\Phi_j$ for every $0\leq s\leq t\leq T$.

Since $\cgr \geq 0$, Cauchy--Schwarz in the estimate with $s = 0$ gives
\[
    \norm{U}_{C_M}
    \leq \Lambda(T,0) \left(\norm{\gamma_0 U}_{M(0)}
    + \sqrt{T}\norm{LU}_{L^2_{M^{-1}}}\right)
    \leq \Lambda(T,0)\sqrt{1+T}\norm{U}_X.
\]
This proves continuity of the embedding.
\end{proof}

The forward estimate gives explicit stability constants. Set
\[
\begin{gathered}
    \Cvol(T) = \Lambda(T,0)\sqrt{T + \frac{4T^2}{\pi^2}}, \qquad
    \Cgraph(T) = \sqrt{1 + \Cvol(T)^2}, \\
    C_\infty(T)
    = \left(\Lambda(T,0)^2 + \int_0^T \Lambda(T,s)^2 \dd s \right)^{1/2}.
\end{gathered}
\]

\begin{corollary}[Stability with homogeneous spatial boundary conditions]
\label{cor:homogeneous-stability}
For every $U \in X_0$,
\[
\begin{gathered}
    \norm{U}_{L^2_M} \leq \Cvol(T)\norm{AU}_{\cF},
    \qquad
    \norm{U}_{C_M} \leq C_\infty(T)\norm{AU}_{\cF}, \\
    \norm{AU}_{\cF}
    \leq \norm{U}_X
    \leq \Cgraph(T)\norm{AU}_{\cF}.
\end{gathered}
\]
If $\gamma_0U=0$, the same estimates hold with the smaller constants
\[
  \Cvol(T)=\frac{2T}{\pi}\Lambda(T,0),\quad
  \Cgraph(T)=\sqrt{1+\Cvol(T)^2},\quad
  C_\infty(T)=\norm{\Lambda(T,\cdot)}_{L^2(J)} .
\]
\end{corollary}

\begin{proof}
Put $a = \norm{\gamma_0 U}_{M(0)}$, $r(t) = \norm{(LU)(t)}_{M(t)^{-1}}$, and $b = \norm{r}_{L^2(J)}$, so $\norm{AU}_{\cF}^2 = a^2 + b^2$. For $w(t) = \int_0^t r(s) \dd s$, reflection across $T$ gives an element of $H_0^1(0,2T)$, doubling the squared $L^2$ norms of the function and its derivative. Poincar\'e's inequality therefore gives $\norm{w}_{L^2(J)} \leq \frac{2T}{\pi}b$, with equality for $w(t) = \sin\left(\frac{\pi t}{2T}\right)$.

Since $\Lambda(t,s) \leq \Lambda(T,s) \leq \Lambda(T,0)$ for $0 \leq s \leq t \leq T$, the forward estimate, the triangle inequality and Cauchy--Schwarz give
\[
\begin{aligned}
    \norm{U}_{L^2_M}
    &\leq \Lambda(T,0) \left(\sqrt{T}\,a + \frac{2T}{\pi}b\right)
    \leq \Cvol(T)\norm{AU}_{\cF}, \\
    \norm{U}_{C_M}
    &\leq \Lambda(T,0)a + \norm{\Lambda(T,\cdot)}_{L^2(J)}b
    \leq C_\infty(T)\norm{AU}_{\cF}.
\end{aligned}
\]
The graph bounds follow from $\norm{U}_X^2 = \norm{U}_{L^2_M}^2 + \norm{AU}_{\cF}^2$. Setting $a = 0$ gives the zero-initial-value estimates.
\end{proof}

\subsection{Adjoint domain and estimates}
\label{subsec:adjoint-uniqueness}
We use adjoint uniqueness to prove homogeneous solvability. Consider the operator $\Lini \colon \dom\Lini \subset L^2(J;H) \to L^2(J;H)$ given by
\[
    \dom\Lini = \set{U \in X_0 \colon \gamma_0 U = 0},
    \qquad \Lini U = LU.
\]
Boundedness of $\gamma_0$ makes $\dom\Lini = X_0 \cap \ker\gamma_0$ closed in $X_0$. The $X$ norm on this subspace is equivalent to the operator graph norm, so $\Lini$ is closed. Its domain is dense in $L^2(J;H)$ because it contains the fields $\eta e$ with $\eta \in \cD(J)$ and $e \in E$.

To describe the adjoint terminal problem, we reverse time. For an $H$-valued field $F$, write $\widehat{F}(s) = F(T-s)$. The reversed coefficients are
\begin{equation}\label{eq:time-reversed-adjoint}
    \widehat{M}(s) = M(T-s), \qquad
    \widehat{N}(s) = (N^\ast - \pt M)(T-s).
\end{equation}
The reversed problem uses $-K$ with domain $W$ and homogeneous boundary conditions specified by $\Vad$. Its restriction to $\Vad$ is $B^\ast$, whose adjoint is $B$ with domain $V$. The standing assumptions hold with unchanged $W$ and $E$. Write $\widehat{L}$, $\widehat{X}$, $\widehat{X}_0$ and $\widehat{\gamma}_0$ for the corresponding evolution operator, graph spaces and initial trace.

Indeed, for $h\in H$ the coordinates $(N(t)^\ast h,e_j)_H=(h,N(t)e_j)_H$ in a countable orthonormal basis are measurable, so $N^\ast h$ is strongly measurable. For a regular field $Z$ the product rule gives
\[
\begin{aligned}
    (\widehat L\widehat Z)(s)
      &=\big[-M\pt Z-KZ+(N^\ast-\pt M)Z\big](T-s)\\
      &=\big[-\pt(MZ)-KZ+N^\ast Z\big](T-s)
       =\widehat{L^\dagger Z}(s).
\end{aligned}
\]
Testing in time and changing variables gives the same identity in distributions. Reversing twice gives $\widehat L^\dagger\widehat\Phi=\widehat{L\Phi}$.

Define the terminal test space by
\begin{equation}\label{eq:adjoint-domain-reversal}
    \Yad = \set{Z \in X \cap C([0,T];H) \colon \widehat{Z} \in \widehat{X}_0,\ Z(T) = 0}.
\end{equation}
The condition $\widehat{Z} \in \widehat{X}_0$ imposes the homogeneous adjoint spatial condition weakly. We view $\Yad$ as a subspace of $X$. The following lemma proves that it is closed and that the inherited norm is equivalent to
\[
    \norm{Z}_{\Yad} = \norm{L^\dagger Z}_{L^2_{M^{-1}}},
\]
which we use below.

\begin{lemma}[Adjoint domain and estimates]
\label{lem:terminal-adjoint-uniqueness}
The space $\Yad$ is closed in $X$, and $\dom\Lini^\ast = \Yad$ with $\Lini^\ast Z = L^\dagger Z$, where $\Lini^\ast$ denotes the adjoint with respect to the unweighted inner product $(\cdot,\cdot)_J$. For $Z \in \Yad$,
\[
    \norm{Z}_{L^2_M} + \norm{Z}_{C_M}
    \lesssim \norm{Z}_{\Yad}, \qquad
    \norm{Z}_{\Yad} \simeq \norm{Z}_X.
\]
Thus $\Yad$ is Hilbert in the stated norm and $\ker\Lini^\ast = \set{0}$. Moreover, $\Yad \cap \Xreg = \Yar$.
\end{lemma}

\begin{proof}
Let $Z \in \dom\Lini^\ast$ and put $h = \Lini^\ast Z$. By the definition of the adjoint,
\begin{equation}\label{eq:adjoint-weak-boundary}
    (Z,L\Phi)_J = (h,\Phi)_J \qquad(\Phi \in \dom\Lini).
\end{equation}
Taking $\Phi(t) = \eta(t)e$, with $\eta \in \cD(J)$ and $e \in E$, gives $L^\dagger Z = h$ in $\cD'(J;E')$. Since $LZ = -h - \Qe Z \in L^2(J;H)$, we have $Z \in \widetilde{X}$ and $MZ \in H^1(J;E')$. Now allow $\eta \in C^\infty([0,T])$ with $\eta(0) = 0$. Integration by parts gives
\[
    0 = (Z,L(\eta e))_J - (h,\eta e)_J
    = \eta(T)\pair{\mu_T Z}{e}.
\]
Choosing $\eta(T) = 1$ and varying $e \in E$ yields $\mu_T Z = 0$. The reversed coefficients then give $\widehat{Z} \in \widehat{X}$, $\widehat{\gamma}_0\widehat{Z} = 0$, and $\widehat{L}\widehat{Z} = \widehat{h}$.

For $\Phi \in \Xregzero$ with $\Phi(0) = 0$, changing variables in~\eqref{eq:adjoint-weak-boundary} gives
\[
    (\widehat{Z},\widehat{L}^\dagger\widehat{\Phi})_J - (\widehat{h},\widehat{\Phi})_J
    = (Z,L\Phi)_J - (h,\Phi)_J = 0.
\]
The fields $\widehat{\Phi}$ are precisely the regular adjoint tests for the reversed problem. Their spatial values lie in $V$ and they vanish at $T$. Since $\widehat{Z}$ has zero initial trace, \eqref{eq:weak-homogeneous-boundary} gives $\widehat{Z} \in \widehat{X}_0$. Proposition~\ref{prop:strong-continuity-and-energy}, applied to $\widehat{Z}$, now gives $Z \in C([0,T];H)$ and $Z(T) = 0$. Continuity identifies $\mu_0 Z = M(0)Z(0)$, so $Z \in X$ and hence $Z \in \Yad$.

Conversely, let $Z \in \Yad$ and set $h = L^\dagger Z$. Then $\widehat{Z} \in \widehat{X}_0$ has zero initial value and $\widehat{L}\widehat{Z} = \widehat{h}$. For $\Phi\in\Xregzero$ with $\Phi(0)=0$, the test $\widehat\Phi$ satisfies $\widehat\Phi(T)=0$. Since $\widehat{\gamma}_0\widehat Z=0$, the reversed boundary identity gives
\[
    (Z,L\Phi)_J=(\widehat Z,\widehat L^\dagger\widehat\Phi)_J
       =(\widehat h,\widehat\Phi)_J=(h,\Phi)_J .
\] Lemma~\ref{lem:backward-time-averaging} extends this identity to every $\Phi \in \dom\Lini$. Thus $Z \in \dom\Lini^\ast$ and $\Lini^\ast Z = L^\dagger Z$.

If $Z_j \in \Yad$ converges to $Z$ in $X$, then $Z_j \to Z$ and $L^\dagger Z_j \to L^\dagger Z$ in $L^2(J;H)$. Closedness of $\Lini^\ast$ therefore gives $Z \in \Yad$, proving closedness in $X$.

Proposition~\ref{prop:strong-continuity-and-energy} and Corollary~\ref{cor:homogeneous-stability}, applied to $\widehat{Z}$ with zero initial value, give the stated $L^2_M$ and $C_M$ estimates. Together with $LZ = -L^\dagger Z - \Qe Z$ and $\gamma_0 Z = Z(0)$, these estimates give $\norm{Z}_X \lesssim \norm{Z}_{\Yad}$. The same identity and boundedness of $\Qe$ give the reverse inequality. Completeness follows from closedness in $X$, and the estimate gives the trivial kernel.

For regular fields, reversing Proposition~\ref{prop:regular-boundary-agreement} gives $\Yad \cap \Xreg = \Yar$.
\end{proof}

\subsection{Homogeneous and terminal solvability}
\label{subsec:homogeneous-isomorphism-proof}
Adjoint uniqueness now completes the proof of homogeneous solvability. We then obtain terminal solvability by time reversal. Its solution operator will be used in Section~\ref{sec:inhomogeneous-boundary} to characterize admissible boundary data and their natural norm.

\begin{proof}[Proof of Theorem~\ref{thm:homogeneous-isomorphism}]
Corollary~\ref{cor:homogeneous-stability} makes $A|_{X_0}$ injective with closed range. If $AU_j$ converges in $\cF$, the estimate makes $U_j$ Cauchy in $X_0$, and its limit has the limiting data.

Let $(g,h) \in \cF$ be orthogonal to $A(X_0)$ and set $Z = M^{-1}g$. The weighted inner product gives
\[
    (Z,L\Phi)_J + (M(0)h,\gamma_0\Phi)_H = 0 \qquad(\Phi \in X_0).
\]
Testing with $\Phi \in \dom\Lini$ gives $Z \in \dom\Lini^\ast$ and $\Lini^\ast Z = 0$. Lemma~\ref{lem:terminal-adjoint-uniqueness} yields $Z = 0$, hence $g = 0$. Constant fields $\Phi(t) = e$, with $e \in E$, then give $(M(0)h,e)_H = 0$. Density of $E$ in $H$ and invertibility of $M(0)$ imply $h = 0$. The range has trivial orthogonal complement and is closed, so it equals $\cF$.

The remaining estimates and endpoint assertions follow from Proposition~\ref{prop:strong-continuity-and-energy} and Corollary~\ref{cor:homogeneous-stability}. Choosing $\cgr = \overline{\cgr}$ gives dependence only on the stated coefficient bounds and $T$.
\end{proof}

\begin{corollary}[Terminal solvability]
\label{cor:terminal-solvability}
The map $L^\dagger \colon \Yad \to L^2_{M^{-1}}$ is an isometric isomorphism.
\end{corollary}

\begin{proof}
For $h \in L^2_{M^{-1}}$, Theorem~\ref{thm:homogeneous-isomorphism} applied to the reversed problem gives a unique $\widehat{Z} \in \widehat{X}_0$ with $\widehat{L}\widehat{Z} = \widehat{h}$ and $\widehat{\gamma}_0\widehat{Z} = 0$. Time reversal and Lemma~\ref{lem:terminal-adjoint-uniqueness} give the unique $Z \in \Yad$ satisfying $L^\dagger Z = h$. The definition of the norm makes this bijection isometric.
\end{proof}

\subsection{Regular approximation}
\label{subsec:regular-approximation}
We use the homogeneous solution operator $S_0$ to extend time averaging to arbitrary initial values. The same averaging argument, with time reversed, approximates the terminal adjoint tests.

\begin{lemma}[Regular approximation]
\label{lem:evolution-graph-density}
The regular spaces satisfy
\[
    \overline{\Xregzero}^{\,X} = X_0, \qquad
    \overline{\Xreg}^{\,X} = X, \qquad
    \overline{\Yar}^{\,X} = \overline{\Yar}^{\,\Yad} = \Yad.
\]
For $X_0$ and $X$, fields with zero initial value admit regular approximants with zero initial value.
\end{lemma}

\begin{proof}
Let $U\in X$ and $\uin=\gamma_0 U$. For $\uin=0$ the averages in Lemma~\ref{lem:backward-time-averaging} converge in $X$, have zero initial value and preserve the homogeneous boundary condition whenever $U\in X_0$.

For arbitrary $\uin$ we need convergence of the residual in $L^2(J;H)$. The initial term in~\eqref{eq:averaged-residual} contains $k_\varepsilon$, with $\norm{k_\varepsilon}_{L^2(J)}=\varepsilon^{-1/2}$. We therefore correct the initial value before averaging. Choose $a_j\in E$ with $a_j\to\uin$ in $H$ and set
\[
    U_j=U+S_0(0,a_j-\uin).
\]
The correction has zero forcing and homogeneous boundary conditions, so $LU_j=LU$, $D_\partial U_j=D_\partial U$ and $\gamma_0U_j=a_j$. Moreover,
$\norm{U_j-U}_X\leq\Cgraph(T)\norm{a_j-\uin}_{M(0)}\to0$.
For each fixed $j$, the field $U_j-a_j$ has zero initial value, so it belongs to the $X$-closure of $\Xreg$. The constant field $a_j$ belongs to $\Xregzero$, hence $U_j$ belongs to the same closure. Taking $j\to\infty$ gives the assertion for $U$. If $U\in X_0$, the same argument takes place in $X_0$ with $\Xregzero$ in place of $\Xreg$.

Finally, let $Z \in \Yad$. Its reversal $\widehat{Z} \in \widehat{X}_0$ has zero initial value. Apply Lemma~\ref{lem:backward-time-averaging} in the reversed problem. Reversing the regular approximants gives $Z_j \in \Yar$ with
\[
    \norm{Z_j-Z}_{\Yad}
    = \norm{L^\dagger Z_j-L^\dagger Z}_{L^2_{M^{-1}}}
    \longrightarrow 0.
\]
Norm equivalence and closedness of $\Yad$ in $X$ give the same closure in $X$.
\end{proof}

\Needspace{25\baselineskip}
\begin{corollary}[Wave equation with zero boundary pressure]\label{cor:wave-homogeneous}
Let $H=L^2(\Omega)\times L^2(\Omega)^d$. For $(f_v,f_\sigma)\in L^2(Q)^{d+1}$ and $(v_0,\sigma_0)\in H$, consider
\[
\begin{aligned}
    \pt v-\divv\sigma &= f_v,\qquad
    \pt\sigma-\nabla v = f_\sigma &&\text{in }Q,\\
    v &= 0 &&\text{on }\Sigma,\\
    (v,\sigma)(0)&=(v_0,\sigma_0) &&\text{in }\Omega .
\end{aligned}
\]
The regular adjoint tests are
\[
    \Yar=\left\{(w,\zeta)\ \middle|\
    \begin{aligned}
        & w\in H^1(J;L^2(\Omega))\cap L^2(J;H_0^1(\Omega)),\\
        & \zeta\in H^1(J;L^2(\Omega)^d)\cap L^2(J;H(\divv;\Omega)),\\
        & (w,\zeta)(T)=0
    \end{aligned}\right\}.
\]
In particular, $w|_\Sigma=0$ and the normal trace of $\zeta$ is free. For any $U=(v,\sigma)\in X$, write $(f_v,f_\sigma)=LU$ and $(v_0,\sigma_0)=\gamma_0U$. Then, for $Z=(w,\zeta)\in\Yar$,
\begin{equation}\label{eq:wave-boundary-functional}
    \pair{D_\partial U}{Z}
      =(v,\divv\zeta)_Q-(\sigma,\pt\zeta)_Q
       -(f_\sigma,\zeta)_Q-(\sigma_0,\zeta(0))_\Omega .
\end{equation}
We impose $v|_\Sigma=0$ weakly by requiring $U$ to belong to
\[
    X_0=\set{U\in X\colon\pair{D_\partial U}{Z}=0\ \text{for all }Z\in\Yar}.
\]
This is the trial space of~\cite[Section~3]{FGK26}. The map
\[
    (v,\sigma)\longmapsto
    (\pt v-\divv\sigma,\pt\sigma-\nabla v,\gamma_0(v,\sigma))
\]
is an isomorphism from $X_0$ onto $L^2(Q)^{d+1}\times H$. In particular, the problem has a unique solution in $X_0$. This solution belongs to $C([0,T];H)$ and attains its initial value in $H$.
\end{corollary}
\begin{proof}
Inserting $\Vad=H_0^1(\Omega)\times H(\divv;\Omega)$ from Remark~\ref{rem:wave-domains} into the definition of $\Yar$ gives the stated test space. For regular $U$, the term $b_n(\sigma,w)$ vanishes since $w|_\Sigma=0$. Using $\nabla v=\pt\sigma-f_\sigma$ gives
\[
\begin{aligned}
    \pair{D_\partial U}{Z}
       &=\int_J b_n(\zeta,v)\dt
         =(v,\divv\zeta)_Q+(\pt\sigma-f_\sigma,\zeta)_Q,\\
    (\pt\sigma,\zeta)_Q
       &=-(\sigma,\pt\zeta)_Q-(\sigma_0,\zeta(0))_\Omega,
\end{aligned}
\]
where we used $\zeta(T)=0$. This proves~\eqref{eq:wave-boundary-functional} for regular fields. Lemma~\ref{lem:evolution-graph-density} extends it to all $U\in X$. The isomorphism and time continuity follow from Theorem~\ref{thm:homogeneous-isomorphism}.

To compare the trial spaces, take $U\in X$. Tests of compact support give the distributional equations in~\cite[Section~3]{FGK26}. Restricting the initial trace to $H_0^1(\Omega)^{d+1}\subset E$ gives the trace used there. Each scalar test $\phi$ of the boundary functional $D$ in that work satisfies $\nabla\phi\in H^1(J;L^2(\Omega)^d)$, $\Delta\phi\in L^2(Q)$ and $\nabla\phi(T)=0$. Thus $(0,-\nabla\phi)\in\Yar$ and $\pair{D(v,\sigma)}{\phi}=\pair{D_\partial U}{(0,-\nabla\phi)}$. Hence $X_0\subset\ker D$. Conversely, let $U\in\ker D$. By Theorem~\ref{thm:homogeneous-isomorphism}, there exists a unique $\widetilde U\in X_0$ with the same forcing and initial data as $U$. Since $X_0\subset\ker D$, uniqueness in~\cite[Theorem~3.5]{FGK26} implies that $U=\widetilde U\in X_0$.
This proves the reverse inclusion.
\end{proof}

\section{Inhomogeneous boundary problem}
\label{sec:inhomogeneous-boundary}
For given forcing and initial data $F$, every solution of $AU=F$ can be written as $U=S_0F+k$ with $k\in\ker A$. Since $S_0 F$ satisfies the homogeneous boundary condition, we have $D_\partial U=D_\partial k$. Hence, to determine which boundary data can be prescribed independently of $F$, it suffices to consider solutions with zero forcing and initial value.

\subsection{Admissible boundary data and their natural norm}
\label{subsec:weak-boundary-range}
We extend the weak boundary functional to the full adjoint test space. Formula~\eqref{eq:weak-boundary-functional}, weighted Cauchy--Schwarz and Lemma~\ref{lem:terminal-adjoint-uniqueness} give
\[
    \abs{\pair{D_\partial U}{Z}}
    \lesssim \norm{U}_X\norm{Z}_{\Yad} \qquad(U \in X,\ Z \in \Yar).
\]
The density in Lemma~\ref{lem:evolution-graph-density} therefore gives a unique bounded extension $D_\partial \colon X \to \Yad'$, with unchanged kernel $X_0$. Formula~\eqref{eq:weak-boundary-functional} remains valid for every $Z \in \Yad$.

Define the space of admissible boundary data by $\Gnat = D_\partial X$, equipped with the inherited dual norm
\begin{equation}\label{eq:dual-boundary-norm}
    \norm{\lambda}_{\Gnat}
    = \norm{\lambda}_{\Yad'}
    = \sup_{0 \neq Z \in \Yad} \frac{\abs{\pair{\lambda}{Z}}}{\norm{L^\dagger Z}_{L^2_{M^{-1}}}} \qquad(\lambda \in \Gnat).
\end{equation}
To characterize this range, introduce
\[
    \YE = \Span\set{\eta e \colon e \in E,\ \eta \in C^\infty([0,T]),\ \eta(T) = 0}
    \subset \Yar.
\]
The time factors may be nonzero at $0$, so cancellation on $\YE$ also excludes initial-value contributions. We seek $U \in X$ satisfying
\begin{equation}\label{eq:weak-boundary-problem}
    AU = F = (f,U_0) \in \cF, \qquad
    D_\partial U = \lambda \in \Gnat.
\end{equation}
The following theorem characterizes the admissible functionals and proves solvability for independent $F$ and $\lambda$.

\begin{theorem}[Boundary range, norm and well-posedness]
\label{thm:boundary-range-and-norm}
The admissible boundary data form the closed subspace
\begin{equation}\label{eq:attainable-boundary-data}
    \Gnat = \set{\lambda \in \Yad' \colon \pair{\lambda}{Z} = 0 \ (Z \in \YE)}.
\end{equation}
Their natural norm satisfies
\begin{equation}\label{eq:boundary-response-norm}
    \norm{D_\partial U}_{\Gnat}
    = \norm{U-S_0(AU)}_{L^2_M} \qquad(U \in X).
\end{equation}
The field $U-S_0(AU)$ has the boundary datum of $U$, zero forcing and zero initial value.

One has $X = X_0 \oplus \ker A$ with bounded projections. The restriction $D_\partial|_{\ker A} \colon \ker A \to \Gnat$ is an isometric isomorphism when $\ker A$ carries the inherited $X$ norm. Denote its inverse by $S_\partial$. The map
\[
    A_\partial \colon X \to \cF \times \Gnat, \qquad
    A_\partial U = (AU,D_\partial U),
\]
is an isomorphism, with
\begin{equation}\label{eq:boundary-decomposition}
    A_\partial^{-1}(F,\lambda) = S_0F + S_\partial\lambda.
\end{equation}
For every $U \in X$,
\begin{equation}\label{eq:boundary-graph-equivalence}
    \frac{1}{1+\Cvol(T)}\norm{U}_X
    \leq \norm{A_\partial U}_{\cF \times \Gnat}
    \leq (1+\Cvol(T))\norm{U}_X.
\end{equation}
\end{theorem}

\begin{proof}
\emph{Decomposition and norm.}
For $U \in X$, one has $S_0(AU) \in X_0$ and $U-S_0(AU) \in \ker A$. Homogeneous uniqueness gives $X_0 \cap \ker A = \set{0}$, while boundedness of $S_0$ and $A$ makes the complementary projections $S_0A$ and $I-S_0A$ bounded.

For $k \in \ker A$, formula~\eqref{eq:weak-boundary-functional} reduces to $\pair{D_\partial k}{Z} = (k,L^\dagger Z)_J$. Corollary~\ref{cor:terminal-solvability} therefore gives
\[
    \norm{D_\partial k}_{\Gnat}
    = \sup_{0 \neq h \in L^2_{M^{-1}}} \frac{\abs{(k,h)_J}}{\norm{h}_{L^2_{M^{-1}}}}
    = \norm{k}_{L^2_M}
    = \norm{k}_X.
\]
The middle equality follows from weighted Cauchy--Schwarz, with equality for $h = Mk$ when $k \neq 0$. Since $D_\partial(S_0(AU)) = 0$, this proves~\eqref{eq:boundary-response-norm} and $\Gnat = D_\partial(\ker A)$. The space $\ker A$ is closed in $X$, so its isometric image is complete and hence closed in $\Yad'$.

\emph{Range characterization.}
For $U \in \widetilde{X}$, $e \in E$ and $\eta \in C^\infty([0,T])$ with $\eta(T) = 0$, the distributional identity defining $L$ and integration by parts give
\[
    (U,L^\dagger(\eta e))_J - (LU,\eta e)_J
    = \eta(0)\pair{\mu_0U}{e}.
\]
For $U \in X$, the initial term in~\eqref{eq:weak-boundary-functional} cancels the right-hand side. Thus $D_\partial U$ vanishes on $\YE$.

Conversely, let $\lambda \in \Yad'$ vanish on $\YE$. For $h\in L^2_{M^{-1}}$, set $Z=(L^\dagger)^{-1}h$. By Corollary~\ref{cor:terminal-solvability}, $\norm{Z}_{\Yad}=\norm{h}_{L^2_{M^{-1}}}$. Thus $h\mapsto\pair{\lambda}{Z}$ is a continuous functional on $L^2_{M^{-1}}$. If $p$ is its Riesz representative, then
\[
    \pair{\lambda}{Z}=(p,h)_{L^2_{M^{-1}}}=(M^{-1}p,h)_J.
\]
Putting $k=M^{-1}p\in L^2_M$ gives
\[
    \pair{\lambda}{Z} = (k,L^\dagger Z)_J \qquad(Z \in \Yad).
\]
Taking $Z = \eta e$ with $\eta \in \cD(J)$ and $e \in E$ gives $Lk = 0$ in $\cD'(J;E')$, hence $k \in \widetilde{X}$. Now choose $\eta \in C^\infty([0,T])$ with $\eta(T) = 0$ and $\eta(0) = 1$. The preceding integration-by-parts identity gives $\pair{\mu_0k}{e} = 0$ for every $e \in E$. Thus $k \in X$, $Ak = 0$, and $\lambda = D_\partial k$, proving~\eqref{eq:attainable-boundary-data}.

\emph{Isomorphism and estimates.}
For the isomorphism we use the construction in~\cite[Theorem~2.1]{Ste14}. Formula~\eqref{eq:boundary-decomposition} solves the problem for arbitrary $F,\lambda$, and $X_0 \cap \ker A = \set{0}$ gives uniqueness.

Put $F = AU$ and $k = U-S_0F$. In the product space $\cF \times L^2_M$, the norms of $(F,U)$ and $(F,k)$ are $\norm{U}_X$ and $\norm{A_\partial U}_{\cF \times \Gnat}$, respectively. The reverse triangle inequality and Corollary~\ref{cor:homogeneous-stability} give
\[
    \abs{\norm{U}_X-\norm{A_\partial U}_{\cF \times \Gnat}}
    \leq \norm{S_0F}_{L^2_M}
    \leq \Cvol(T)\norm{F}_{\cF}.
\]
Since $\norm{F}_{\cF}$ is bounded by each of the two norms on the left, both inequalities in~\eqref{eq:boundary-graph-equivalence} follow.
\end{proof}

Thus a boundary functional initially defined on $\Yar$ is admissible precisely when it is bounded in the $\Yad$ norm and vanishes on $\YE$. This test does not require a prescribed Hilbert space for the physical boundary data.

\Needspace{10\baselineskip}
\begin{corollary}[Admissible pressure data for the wave equation]\label{cor:wave-natural}
Let $\cT=H^{1/2}(\partial\Omega)$ and $g\in L^2(J;\cT)$. In the wave problem of Corollary~\ref{cor:wave-homogeneous}, replace $v|_\Sigma=0$ by $v|_\Sigma=g$. On the same test space $\Yar$ this means $D_\partial U=\lambda_g$, where
\begin{equation}\label{eq:wave-pressure}
    \pair{\lambda_g}{Z}=\int_J\pair{\gamma_n\zeta(t)}{g(t)}_{\cT',\cT}\dt
    \qquad (Z=(w,\zeta)\in\Yar).
\end{equation}
There is a unique solution in $X$ for every forcing $(f_v,f_\sigma)\in L^2(Q)^{d+1}$ and initial state $(v_0,\sigma_0)\in H$ if and only if there exists $C_g\geq0$ such that
\[
    \abs{\pair{\lambda_g}{Z}}
       \leq C_g\big(\norm{\pt w-\divv\zeta}_Q^2+
                        \norm{\pt\zeta-\nabla w}_Q^2\big)^{1/2}
       \qquad(Z\in\Yar).
\]
The optimal constant satisfies
\begin{equation}\label{eq:wave-pressure-norm}
    C_g^2=\norm{\lambda_g}_{\Gnat}^2=\norm{v_g}_Q^2+\norm{\sigma_g}_Q^2 ,
\end{equation}
where $(v_g,\sigma_g)$ is the wave driven by the boundary pressure alone,
\[
    \pt v_g-\divv\sigma_g=0,\qquad \pt\sigma_g-\nabla v_g=0,\qquad
    v_g|_\Sigma=g,\qquad \gamma_0(v_g,\sigma_g)=0 .
\]
\end{corollary}
\begin{proof}
For $U\in\Xreg$, the proof of Corollary~\ref{cor:wave-homogeneous} and~\eqref{eq:normal-green} give
\[
    \pair{D_\partial U}{Z}=\int_J b_n(\zeta,v)\dt
       =\int_J\pair{\gamma_n\zeta}{v|_{\partial\Omega}}_{\cT',\cT}\dt .
\]
If $Z\in\YE$, then $\gamma_n\zeta=0$ by Remark~\ref{rem:wave-operator}, so $\pair{\lambda_g}{Z}=0$. Since $M=I$ and $N=0$, $L^\dagger=-L$ and
\[
    \norm{Z}_{\Yad}^2
       =\norm{\pt w-\divv\zeta}_Q^2+\norm{\pt\zeta-\nabla w}_Q^2 .
\]
Thus the estimate is exactly the condition that $\lambda_g$ extend continuously from $\Yar$ to $\Yad$. By density the least constant equals the dual norm in~\eqref{eq:dual-boundary-norm}. Theorem~\ref{thm:boundary-range-and-norm} gives the equivalence. For $U_g=(v_g,\sigma_g)$ we have $AU_g=0$, so~\eqref{eq:boundary-response-norm} gives
\[
    \norm{\lambda_g}_{\Gnat}=\norm{U_g-S_0(AU_g)}_{L^2_M}
         =\big(\norm{v_g}_Q^2+\norm{\sigma_g}_Q^2\big)^{1/2}.
\]
\end{proof}

A sufficient condition for admissibility is the existence of a spatial lift with integrable time derivative. Such a lift need not itself belong to $X$.

\begin{lemma}[Boundary data given by a spatial lift]\label{lem:spatial-lift}
If $R_b\in W^{1,1}(J;W)$, then the functional
\[
    \pair{\lambda}{Z}=\int_J b(R_b(t),Z(t))\dt\qquad (Z\in\Yar)
\]
extends to an element of $\Gnat$ and
$\norm{\lambda}_{\Gnat}\lesssim\norm{R_b}_{W^{1,1}(J;W)}$.
\end{lemma}
\begin{proof}
We have $b(W,E)=0$. To verify boundedness, integrate by parts in time,
\[
\begin{aligned}
    \pair{\lambda}{Z}
       &=(R_b,L^\dagger Z)_J
          -\int_J (M\pt R_b+KR_b+NR_b,Z)_H\dt\\
       &\quad -(M(0)R_b(0),Z(0))_H.
\end{aligned}
\]
The embedding $W^{1,1}(J;W)\hookrightarrow C([0,T];W)$ bounds the first and last terms together with Lemma~\ref{lem:terminal-adjoint-uniqueness}. The same lemma bounds $\norm{Z}_{C([0,T];H)}$, so $\pt R_b\in L^1(J;H)$ suffices for the integral. Theorem~\ref{thm:boundary-range-and-norm} proves the assertion.
\end{proof}

\subsection{Boundary data with prescribed norms}
\label{subsec:prescribed-boundary-norms}
Computing the natural norm~\eqref{eq:dual-boundary-norm} generally requires an auxiliary solve. A prescribed Hilbert norm, such as a boundary $L^2$ norm, can make the mismatch directly evaluable. Earlier least-squares analysis of stationary transport distinguishes natural inflow norms from stronger boundary penalties~\cite{MRS00}. The following theorem assumes an embedding into $\Gnat$. Proposition~\ref{prop:boundary-observation} gives a criterion for admissibility and boundedness.

Let $G$ be Hilbert and let $I_G \colon G \to \Gnat$ be bounded, linear and injective, with
\begin{equation}\label{eq:boundary-data-injection}
    \norm{I_Gg}_{\Gnat}
    \leq C_I\norm{g}_G \qquad(g \in G).
\end{equation}
The map assigns each datum its weak boundary functional. No reverse estimate or closedness of $I_G(G)$ in $\Gnat$ is assumed. Define
\[
    X_G = \set{U \in X \colon D_\partial U \in I_G(G)}, \quad \gamma_GU = I_G^{-1}D_\partial U, \quad
    \norm{U}_{X_G}^2 = \norm{U}_X^2+\norm{\gamma_GU}_G^2.
\]
Thus $\gamma_GU$ is the boundary value representing $D_\partial U$, measured in the prescribed norm.

\begin{theorem}[Well-posedness with a prescribed boundary norm]
\label{thm:prescribed-boundary-norm}
The space $X_G$ is Hilbert, $X_G \hookrightarrow X$, and
\[
    (A,\gamma_G) \colon X_G \to \cF \times G
\]
is an isomorphism. For arbitrary $F \in \cF$ and $g \in G$, its inverse is
\begin{equation}\label{eq:prescribed-data-solution}
    U = S_0F+S_\partial(I_Gg).
\end{equation}
Moreover,
\begin{equation}\label{eq:boundary-trace-kernel}
    \ker\gamma_G = X_0, \qquad
    \norm{U}_{X_G} = \norm{U}_X \quad(U \in X_0).
\end{equation}
With $C_G = \sqrt{1+\Cvol(T)^2+C_I^2}$, every $U \in X_G$ satisfies
\begin{equation}\label{eq:prescribed-norm-equivalence}
    \norm{AU}_{\cF}^2+\norm{\gamma_GU}_G^2
    \leq \norm{U}_{X_G}^2
    \leq C_G^2\left(\norm{AU}_{\cF}^2+\norm{\gamma_GU}_G^2\right).
\end{equation}
Equivalence with the original graph norm is characterized by
\[
    \norm{\cdot}_{X_G} \simeq \norm{\cdot}_X
    \text{ on } X_G
    \quad\Longleftrightarrow\quad
    \norm{g}_G \lesssim \norm{I_Gg}_{\Gnat} \quad(g \in G).
\]
\end{theorem}

\begin{proof}
\emph{Completeness.}
The map $U \mapsto (U,\gamma_GU)$ identifies $X_G$ isometrically with the closed subspace
\[
    \set{(U,g) \in X \times G \colon D_\partial U = I_Gg}.
\]
Closedness follows from boundedness of $D_\partial$ and $I_G$, and injectivity makes $g$ unique. This proves completeness even when $I_G(G)$ is not closed. It is also an instance of~\cite[Theorem~4.5]{BH21}. The norm definition gives the embedding into $X$, and $\ker D_\partial = X_0$ gives~\eqref{eq:boundary-trace-kernel}.

\emph{Solvability and estimates.}
Theorem~\ref{thm:boundary-range-and-norm} gives~\eqref{eq:prescribed-data-solution}, with $AU = F$ and $\gamma_GU = g$, and homogeneous uniqueness gives injectivity. The same decomposition and~\eqref{eq:boundary-response-norm} yield
\[
    \norm{U}_{L^2_M}
    \leq \Cvol(T)\norm{AU}_{\cF} + \norm{I_G(\gamma_GU)}_{\Gnat}
    \leq \Cvol(T)\norm{AU}_{\cF} + C_I\norm{\gamma_GU}_G.
\]
Since $\norm{U}_{X_G}^2 = \norm{U}_{L^2_M}^2 + \norm{AU}_{\cF}^2 + \norm{\gamma_GU}_G^2$, Cauchy--Schwarz proves~\eqref{eq:prescribed-norm-equivalence} and boundedness of the inverse.

\emph{Comparison with the original graph norm.}
To isolate the boundary norm, choose $U=S_\partial(I_Gg)$ for $g\in G$. This field has zero forcing and initial value. Hence $AU=0$ and $\norm{U}_X=\norm{I_Gg}_{\Gnat}$ by~\eqref{eq:boundary-response-norm}. If $\norm{U}_{X_G}\lesssim\norm{U}_X$ on $X_G$, then $\gamma_GU=g$ gives
\[
    \norm{g}_G
    \leq \norm{U}_{X_G}
    \lesssim \norm{U}_X
    = \norm{I_Gg}_{\Gnat}.
\]
Conversely, this reverse boundary estimate and boundedness of $D_\partial$ give
\[
    \norm{\gamma_GU}_G
    \lesssim \norm{D_\partial U}_{\Gnat}
    \lesssim \norm{U}_X \qquad(U \in X_G).
\]
The definition of the $X_G$ norm proves the equivalence.
\end{proof}

\Needspace{10\baselineskip}
\begin{corollary}[A prescribed pressure norm for the wave equation]\label{cor:wave-pressure}
Let $\cT=H^{1/2}(\partial\Omega)$. Every $g\in W^{1,1}(J;\cT)$ satisfies the criterion of Corollary~\ref{cor:wave-natural}, with
\[
    \norm{\lambda_g}_{\Gnat}\lesssim\norm{g}_{W^{1,1}(J;\cT)} .
\]
Choose $G=H^1(J;\cT)$ and $I_Gg=\lambda_g$ as in~\eqref{eq:wave-pressure}. The trial space for prescribed pressure is
\[
    X_G=\set{U\in X\colon D_\partial U=\lambda_g\ \text{for some }g\in G},
    \qquad \gamma_GU=g .
\]
For arbitrary $(f_v,f_\sigma)\in L^2(Q)^{d+1}$, $(v_0,\sigma_0)\in H$ and $g\in G$, the wave problem
\[
\begin{gathered}
    \pt v-\divv\sigma=f_v,\qquad \pt\sigma-\nabla v=f_\sigma\quad\text{in }Q,\\
    v|_\Sigma=g,\qquad \gamma_0(v,\sigma)=(v_0,\sigma_0)
\end{gathered}
\]
has a unique solution $(v,\sigma)\in X_G$, with $v|_\Sigma$ understood as $\gamma_G(v,\sigma)$. Moreover,
\[
    \norm{(v,\sigma)}_{X_G}^2
       \simeq\norm{f_v}_Q^2+\norm{f_\sigma}_Q^2
            +\norm{v_0}_\Omega^2+\norm{\sigma_0}_\Omega^2+\norm{g}_G^2 .
\]
\end{corollary}
\begin{proof}
Let $r(t)$ be the lift of $g(t)$ of least $H^1(\Omega)$ norm. The trace restricted to the orthogonal complement of $H_0^1(\Omega)$ in $H^1(\Omega)$ has a bounded inverse. Hence $R_b=(r,0)$ satisfies
\[
    \norm{R_b}_{W^{1,1}(J;W)}\lesssim\norm{g}_{W^{1,1}(J;\cT)},\qquad
    b(R_b,Z)=b_n(\zeta,r)=\pair{\gamma_n\zeta}{g}_{\cT',\cT}.
\]
Lemma~\ref{lem:spatial-lift} gives the asserted bound. Since $H^1(J;\cT)\hookrightarrow W^{1,1}(J;\cT)$, $I_G$ is bounded.

To see that the pressure is unique, suppose $\lambda_g=0$. For $h\in L^2(\partial\Omega)$ choose $\zeta\in H(\divv;\Omega)$ with $\gamma_n\zeta=h$ as in Remark~\ref{rem:wave-operator}. Taking $Z=(0,\eta\zeta)$ for $\eta\in\cD(J)$ gives
\[
    \int_J\eta(t)(h,g(t))_{\partial\Omega}\dt=0 .
\]
Products $\eta h$ span a dense subspace of $L^2(\Sigma)$, so $g=0$. Thus $I_G$ is injective. Theorem~\ref{thm:prescribed-boundary-norm} now gives unique solvability and the stated estimate.
\end{proof}

To construct $I_G$, represent the action of a datum on an adjoint test by pairing it with a $G$-valued boundary quantity $R_GZ$. Every bounded $I_G$ has such a representation by the Riesz theorem in $G$. The following criterion permits its verification on regular tests.

\begin{proposition}[Boundary embeddings from adjoint tests]
\label{prop:boundary-observation}
Let $G$ be Hilbert and let $R_G \colon \Yar \to G$ be linear, with $R_GZ = 0$ for every $Z \in \YE$. The pairing
\[
    \pair{I_Gg}{Z} = (g,R_GZ)_G \qquad(g \in G,\ Z \in \Yar)
\]
defines a bounded map $I_G \colon G \to \Gnat$ if and only if
\begin{equation}\label{eq:adjoint-observation-bound}
    \norm{R_GZ}_G
    \leq C_I\norm{Z}_{\Yad} \qquad(Z \in \Yar).
\end{equation}
This map is injective if and only if
$\overline{R_G(\Yar)}^{\,G} = G$.
\end{proposition}

\begin{proof}
The estimate and density of $\Yar$ in $\Yad$ extend the pairing uniquely to $\Yad$. Each resulting functional vanishes on $\YE$, so Theorem~\ref{thm:boundary-range-and-norm} places it in $\Gnat$. Conversely, taking the supremum over $\norm{g}_G \leq 1$ gives~\eqref{eq:adjoint-observation-bound} from boundedness of $I_G$. Finally, $\ker I_G = R_G(\Yar)^\perp$, proving the injectivity criterion.
\end{proof}

The estimate can often be obtained from the adjoint energy balance. For $Z \in \Yar$, the regular identity for the reversed problem, \eqref{eq:energy-growth-bound} and Lemma~\ref{lem:terminal-adjoint-uniqueness} give
\begin{equation}\label{eq:adjoint-dissipation-bound}
    \int_J (B^\ast Z(t),Z(t))_H \dt
    = (L^\dagger Z,Z)_J + \frac{1}{2}(\Qe Z,Z)_J - \frac{1}{2} \norm{Z(0)}_{M(0)}^2
    \lesssim \norm{Z}_{\Yad}^2.
\end{equation}
Thus~\eqref{eq:adjoint-observation-bound} follows whenever $\norm{R_GZ}_G^2$ is bounded by a constant times the integral on the left. Vanishing on $\YE$ and density of the range remain separate conditions.

\subsection{Regular approximation with boundary values}
\label{subsec:boundary-graph-density}
To approximate $U$ in $X_G$ we must also approximate $g=\gamma_GU$ in $G$. We assume that the map taking a spatial test to its boundary values is independent of time. This allows us to average $U$ and $g$ over the same time interval.

Let $G_\partial$ be a separable Hilbert space of boundary values at a single time, and choose a bounded linear map
\[
    R_\partial \colon \Vad \to G_\partial,
    \qquad R_\partial e = 0 \quad(e \in E), \qquad
    \overline{R_\partial(\Vad)}^{\,G_\partial} = G_\partial.
\]
Here $\Vad$ carries the spatial graph norm. Set
\[
    G = L^2(J;G_\partial), \qquad
    (R_GZ)(t) = R_\partial(Z(t)) \quad (Z \in \Yar),
\]
and assume~\eqref{eq:adjoint-observation-bound}. Smooth time factors and density of $R_\partial(\Vad)$ give density of $R_G(\Yar)$ in $G$. Proposition~\ref{prop:boundary-observation} therefore defines the bounded injective map
\[
    \pair{I_Gg}{Z}
    = \int_J (g(t),R_\partial Z(t))_{G_\partial} \dt \qquad(g \in G,\ Z \in \Yar).
\]
We use this map to define $X_G$ and $\gamma_G$.

The same pairing determines the boundary value of a primal spatial field. Define
\[
    W_\partial
    = \set{u \in W \colon
        \exists\,\xi \in G_\partial \text{ such that }
        b(u,z) = (\xi,R_\partial z)_{G_\partial}
        \ (z \in \Vad)}.
\]
Dense range of $R_\partial$ makes $\xi$ unique. Define $\gamma_\partial u = \xi$ and equip $W_\partial$ with
\begin{equation}\label{eq:spatial-boundary-trace}
\begin{gathered}
    \norm{u}_{W_\partial}^2
    = \norm{u}_W^2+\norm{\gamma_\partial u}_{G_\partial}^2, \quad
    b(u,z) = (\gamma_\partial u,R_\partial z)_{G_\partial}
    \quad(u \in W_\partial,\ z \in \Vad).
\end{gathered}
\end{equation}
Continuity of $b$ and $R_\partial$ makes the graph of $\gamma_\partial$ closed in $W \times G_\partial$, so $W_\partial$ is Hilbert. Lemma~\ref{lem:boundary-form-domains} gives
\[
    \ker\gamma_\partial = V, \qquad
    E \subset V \subset W_\partial \subset W.
\]
In particular, $W_\partial$ is dense in $H$. Its graph norm controls both the spatial field and its prescribed boundary value.

\begin{proposition}[Regular approximation with boundary values]
\label{prop:boundary-graph-density}
Under the assumptions above,
\begin{equation}\label{eq:boundary-graph-core}
    \XregG
    \coloneqq H^1(J;H) \cap L^2(J;W_\partial)
    = \Xreg \cap X_G, \qquad
    \overline{\XregG}^{\,X_G} = X_G.
\end{equation}
For $U \in \XregG$, one has $(\gamma_GU)(t) = \gamma_\partial(U(t))$ for almost every $t \in J$.
\end{proposition}

\begin{proof}
\emph{Regular fields.}
For $U \in \Xreg$ and $g \in G$, integration by parts and tests $Z(t) = \eta(t)z$, with $\eta \in \cD(J)$ and $z \in \Vad$, show that $D_\partial U = I_Gg$ implies
\[
    b(U(t),z) = (g(t),R_\partial z)_{G_\partial} \qquad(z \in \Vad)
\]
almost everywhere. A countable dense subset of $\Vad$ gives a common exceptional null set. Conversely, this identity implies $D_\partial U = I_Gg$ by integration against regular tests.

The identity means $U(t) \in W_\partial$ and $\gamma_\partial(U(t)) = g(t)$. Closedness of the graph, together with $(U,g) \in L^2(J;W \times G_\partial)$, gives $U \in L^2(J;W_\partial)$. This proves the regular-space identity and identifies the boundary values.

\emph{Time averaging.}
Let $U \in X_G$, put $g = \gamma_GU$, $\uin = \gamma_0U$, and $R = LU-(N-\partial_tM)U$. Testing $D_\partial U = I_Gg$ as in Lemma~\ref{lem:weak-evolution} gives $MU \in H^1(J;(\Vad)')$ and
\[
\begin{gathered}
    \pair{\partial_t(MU)(t)}{z}+(U(t),B^\ast z)_H
    = (R(t),z)_H+(g(t),R_\partial z)_{G_\partial}, \\
    (MU)(0) = M(0)\uin \quad\text{in }(\Vad)'.
\end{gathered}
\]
The first identity holds for every $z \in \Vad$ and almost every $t \in J$. Boundedness of $R_\partial$ controls the additional term in $(\Vad)'$.

Average this identity as in Lemma~\ref{lem:backward-time-averaging} and subtract~\eqref{eq:averaged-evolution} paired in $H$ with $z$. The time derivative and initial-value term cancel. Since $R_\partial z$ is fixed in time, this gives
\[
    (U^\varepsilon(t),B^\ast z)_H - (KU^\varepsilon(t),z)_H
    = (g^\varepsilon(t),R_\partial z)_{G_\partial}.
\]
Here $g^\varepsilon$ is the backward average of the zero extension of $g$. The left-hand side is $b(U^\varepsilon(t),z)$. A countable dense subset of $\Vad$ gives a common exceptional null set, so the regular-field identification yields
\[
    U^\varepsilon \in \XregG, \qquad
    \gamma_GU^\varepsilon = g^\varepsilon.
\]
If $\uin = 0$, Lemma~\ref{lem:backward-time-averaging} and continuity of translations in $G$ give
\[
    \norm{U^\varepsilon-U}_{X_G}^2
    = \norm{U^\varepsilon-U}_X^2 + \norm{g^\varepsilon-g}_G^2
    \longrightarrow 0.
\]

\emph{Arbitrary initial values.}
For general $U \in X_G$, Theorem~\ref{thm:boundary-range-and-norm} gives $U = S_0(AU)+k$, where $k \in X_G \cap \ker A$. By Lemma~\ref{lem:evolution-graph-density}, homogeneous regular fields approximate $S_0(AU)$ in $X$, hence also in $X_G$ by~\eqref{eq:boundary-trace-kernel}. Since $\gamma_0k=0$, the preceding argument approximates $k$ in $X_G$ by fields in $\XregG$. Adding the two approximations proves density.
\end{proof}

Section~\ref{subsec:spatial-core-approximation} reduces conforming convergence to spatial approximation in $W_\partial$.

\section{Least-squares approximation}
\label{sec:conforming-least-squares}
\subsection{Projection and residual error estimates}
\label{subsec:projection-and-residuals}
Let $A_Z \colon Z \to \cR$ denote one of the isomorphisms
\[
    A \colon X_0 \to \cF, \qquad
    A_\partial \colon X \to \cF \times \Gnat, \qquad
    (A,\gamma_G) \colon X_G \to \cF \times G.
\]
The preceding results give
\[
    \norm{A_Z\Phi}_{\cR} \leq b_Z\norm{\Phi}_Z, \qquad
    \norm{\Phi}_Z \leq C_Z\norm{A_Z\Phi}_{\cR} \quad(\Phi \in Z).
\]
The respective constants $(b_Z,C_Z)$ can be chosen as
$(1,\Cgraph(T))$, $(1+\Cvol(T),1+\Cvol(T))$ and $(1,C_G)$.
For data $d \in \cR$, define
\[
    \cJ(\Phi) = \frac{1}{2}\norm{d-A_Z\Phi}_{\cR}^2, \qquad
    \eta(\Phi) = \norm{d-A_Z\Phi}_{\cR}.
\]
On a finite-dimensional conforming linear space $Z_h \subset Z$, let $U_h$ minimize $\cJ$ and set $\eta_h = \eta(U_h)$.

\begin{proposition}[Conforming least squares]
\label{prop:conforming-least-squares}
For $U = A_Z^{-1}d$, the minimizer exists uniquely and satisfies
\[
    (A_Z U_h,A_Z\Psi_h)_{\cR}
    = (d,A_Z\Psi_h)_{\cR} \qquad(\Psi_h \in Z_h).
\]
The matrix in any basis of $Z_h$ is symmetric positive definite. Moreover,
\begin{equation}\label{eq:least-squares-error-bounds}
\begin{gathered}
    \frac{1}{b_Z}\eta(\Phi)
    \leq \norm{U-\Phi}_Z
    \leq C_Z\eta(\Phi)
    \quad(\Phi \in Z), \\
    \norm{U-U_h}_Z
    \leq b_Z C_Z \inf_{\Phi_h \in Z_h}\norm{U-\Phi_h}_Z.
\end{gathered}
\end{equation}
\end{proposition}

\begin{proof}
The form $(A_Z\Phi,A_Z\Psi)_{\cR}$ defines an equivalent Hilbert inner product on $Z$. Orthogonal projection of $U$ onto $Z_h$ gives the normal equations and best approximation in the norm $\norm{A_Z(\cdot)}_{\cR}$. Injectivity of $A_Z$ gives positive definiteness and uniqueness. Since $\eta(\Phi)=\norm{A_Z(U-\Phi)}_{\cR}$, the estimates for $A_Z$ give the first line of~\eqref{eq:least-squares-error-bounds}. For any $\Phi_h\in Z_h$,
\[
    \norm{U-U_h}_Z\leq C_Z\eta_h
       \leq C_Z\eta(\Phi_h)\leq b_Z C_Z\norm{U-\Phi_h}_Z .
\]
Taking the infimum proves the second line.
\end{proof}

\subsection{Boundary formulations and their evaluation}
\label{subsec:boundary-formulations}
For $F = (f,U_0)$, define the forcing and initial mismatch by
\[
    \cJ_0(\Phi;F)
    = \frac{1}{2}\left(\norm{f-L\Phi}_{L^2_{M^{-1}}}^2 + \norm{U_0-\gamma_0\Phi}_{M(0)}^2 \right).
\]

\paragraph{Natural boundary norm.}
For $\lambda \in \Gnat$, use
\[
    \cJ_\partial(\Phi;F,\lambda)
    = \cJ_0(\Phi;F) + \frac{1}{2}\norm{\lambda-D_\partial\Phi}_{\Yad'}^2 \qquad(\Phi \in X).
\]
Proposition~\ref{prop:conforming-least-squares} applies in $X$ with the exact dual inner product. Evaluating~\eqref{eq:dual-boundary-norm} generally requires an auxiliary problem on $\Yad$. Restricting the supremum to a finite-dimensional test space gives a lower bound. Uniform comparison with the full norm on the relevant residuals requires a separate stability estimate. Computable replacements of negative or fractional norms are studied in~\cite{MStS24}. Related approaches use optimal test norms~\cite{Ste24} or avoid fractional boundary norms while retaining dual residuals~\cite{MSS26}.

\paragraph{Prescribed boundary norm.}
Let $G$ and $I_G$ satisfy Theorem~\ref{thm:prescribed-boundary-norm}. For $g \in G$ and $\Phi \in X_G$, set
\begin{equation}\label{eq:prescribed-norm-functional}
    \cJ_G(\Phi;F,g)
    = \cJ_0(\Phi;F) + \frac{1}{2}\norm{g-\gamma_G\Phi}_G^2, \qquad
    \eta(\Phi)
    = \sqrt{2\cJ_G(\Phi;F,g)}.
\end{equation}
For the same datum $\lambda = I_G g$, the natural functional measures the boundary mismatch in the norm $\norm{I_G(g-\gamma_G\Phi)}_{\Gnat}$. The prescribed formulation instead measures $g-\gamma_G\Phi$ in $G$.

For the solution $U = S_0 F + S_\partial(I_G g)$, Proposition~\ref{prop:conforming-least-squares} gives
\[
    \eta(\Phi) \simeq \norm{U-\Phi}_{X_G}, \qquad
    \norm{U-\Phi}_X \lesssim \eta(\Phi) \quad(\Phi \in X_G).
\]
The reverse bound $\eta(\Phi)\lesssim\norm{U-\Phi}_X$ holds uniformly precisely under the reverse boundary estimate of Theorem~\ref{thm:prescribed-boundary-norm}.

\paragraph{Exact boundary enforcement.}
Given a field $U_b \in X$ with $D_\partial U_b = \lambda$, called a lift, minimize $\cJ_0(\cdot;F)$ on $U_b+X_{0,h}$, where $X_{0,h} \subset X_0$ is finite-dimensional and linear. Writing the trial field as $U_b+\Psi_h$ reduces this to the homogeneous problem with data $F-AU_b$, including the initial value. The error belongs to $X_0$, so Proposition~\ref{prop:conforming-least-squares} applies with $Z=X_0$ and best approximation in the affine trial space.

\subsection{Convergence from a dense spatial subspace}
\label{subsec:spatial-core-approximation}
A spatial core is a linear subspace dense in the relevant spatial graph norm, including the boundary norm for $W_\partial$. The regular-density results reduce convergence to approximation of products of smooth time functions and elements of such a core.

\begin{theorem}[Convergence from spatial approximation]
\label{thm:spatial-core-convergence}
Take $(Z,W_\ast) = (X_0,V)$ or $(X,W)$, or take $(Z,W_\ast) = (X_G,W_\partial)$ under the assumptions of Section~\ref{subsec:boundary-graph-density}. Fix a spatial core in $W_\ast$. Finite sums of products $\Phi(t) = \varphi(t)u$, with $\varphi \in C^\infty([0,T])$ and $u$ in the core, are dense in $Z$. Suppose the finite-dimensional conforming linear spaces $Z_h \subset Z$ satisfy
\begin{equation}\label{eq:discrete-core-approximation}
    \lim_{h \to 0}\inf_{\Phi_h \in Z_h} \norm{\Phi-\Phi_h}_Z
    = 0
\end{equation}
for every such product. Then the same limit holds for every $U \in Z$. Consequently, the least-squares minimizers converge in $Z$ for every admissible datum, and their residuals tend to zero.
\end{theorem}

\begin{proof}
The space $H^1(J;H) \cap L^2(J;W_\ast)$ is dense in $Z$ by Lemma~\ref{lem:evolution-graph-density} and Proposition~\ref{prop:boundary-graph-density}. For its elements, the coefficient bounds and the time trace estimate give
\begin{equation}\label{eq:regular-graph-bound}
    \norm{\Phi}_Z
    \lesssim \norm{\Phi}_{H^1(J;H)} + \norm{\Phi}_{L^2(J;W_\ast)}.
\end{equation}
For $Z=X_G$, this also uses $(\gamma_G\Phi)(t)=\gamma_\partial(\Phi(t))$ and the boundary term in the $W_\partial$ norm.

Reflection at both time endpoints followed by smoothing in time approximates each regular field in the intersection norm by smooth $W_\ast$-valued functions. Choose an orthonormal basis of $W_\ast$ from the spatial core, obtained by Gram--Schmidt from a countable dense subset. The corresponding finite-dimensional projections approximate each smoothed function and its time derivative in $L^2(J;W_\ast)$. Indeed, if $P_m$ is the orthogonal projection onto the first $m$ basis functions, then $\norm{(I-P_m)u(t)}_{W_\ast}\leq\norm{u(t)}_{W_\ast}$ and $P_m u(t)\to u(t)$ in $W_\ast$. Apply dominated convergence to $u$ and $\pt u$ and use $\pt(P_m u)=P_m\pt u$. Their images are finite sums of products $\varphi(t)u$ of the stated form. The continuous embedding $W_\ast \hookrightarrow H$ and~\eqref{eq:regular-graph-bound} therefore make these sums dense in $Z$.

For $U\in Z$ and a finite sum $\sum_{i=1}^m\Phi_i$ of such products, linearity of $Z_h$ gives
\[
    \dist_Z(U,Z_h)
    \leq \norm*{U-\sum_{i=1}^m\Phi_i}_Z
        +\sum_{i=1}^m \dist_Z(\Phi_i,Z_h).
\]
Choose the sum first and then let $h\to0$ in~\eqref{eq:discrete-core-approximation}. Density gives the assertion for $U$, and Proposition~\ref{prop:conforming-least-squares} proves convergence of the minimizers and their residuals.
\end{proof}

The spatial boundary conditions determine the choice of core, and the discrete spaces must satisfy~\eqref{eq:discrete-core-approximation}. Convergence rates require additional regularity and corresponding approximation estimates.

\Needspace{10\baselineskip}
\begin{corollary}[Conforming approximation of the wave equation]\label{cor:wave-affine}
Let $U=(v,\sigma)$ solve the zero pressure problem in Corollary~\ref{cor:wave-homogeneous} with $F=((f_v,f_\sigma),(v_0,\sigma_0))$. Let $S_h$ consist of continuous piecewise affine functions on a shape-regular family of conforming simplicial meshes of $Q$ with maximal diameter $h$. Minimize the squared residual of~\cite[Section~4.1]{FGK26},
\begin{equation}\label{eq:wave-functional}
\begin{aligned}
    2\cJ_0((w,\zeta);F)
      &=\norm{f_v-\pt w+\divv\zeta}_Q^2+\norm{f_\sigma-\pt\zeta+\nabla w}_Q^2\\
      &\quad+\norm{v_0-w(0)}_\Omega^2+\norm{\sigma_0-\zeta(0)}_\Omega^2 ,
\end{aligned}
\end{equation}
over $X_{0,h}=\set{(w,\zeta)\in S_h^{d+1}\colon w|_\Sigma=0}$. The minimizer $U_h$ satisfies
\[
    \norm{U-U_h}_X\simeq \eta_h=\sqrt{2\cJ_0(U_h;F)}\longrightarrow0
    \qquad(h\to0).
\]
\end{corollary}
\begin{proof}
A spatial core for $V$ is $C_c^\infty(\Omega)\times C^\infty(\overline\Omega)^d$ by the definition of $H_0^1(\Omega)$ and density of smooth fields in $H(\divv;\Omega)$, see~\cite{BPS19}.

Let $\Phi$ be a product of a core element and a smooth time function. Its nodal interpolant $I_h\Phi$ has zero pressure on $\Sigma$. On each simplex the affine interpolant reproduces the linear Taylor polynomial. The remainder is bounded by $Ch^2$ times the maximum of the second derivatives, and shape regularity gives the corresponding gradient bound of order $h$. Hence, by the initial trace estimate,
\[
    \norm{\Phi-I_h\Phi}_X\lesssim\norm{\Phi-I_h\Phi}_{H^1(Q)^{d+1}}
       \lesssim h\norm{\Phi}_{C^2(\overline Q)^{d+1}} .
\]
Only $\Phi$ is interpolated, so no point values of $U$ are needed. Theorem~\ref{thm:spatial-core-convergence} yields convergence by~\eqref{eq:discrete-core-approximation}. The residual estimate follows from Proposition~\ref{prop:conforming-least-squares} since both $U$ and $U_h$ belong to $X_0$.
\end{proof}

\section{Applications}
\label{sec:applications}
We first treat a scalar--vector system with mixed boundary conditions and variable coefficients. The same system describes heat transport with relaxation in Section~\ref{sec:channel-approximation}.

\subsection{Scalar--vector systems with mixed boundary conditions}
\label{subsec:mixed-scalar-vector}
Let $\Omega \subset \R^d$, $d \geq 2$, be a bounded connected Lipschitz polyhedral domain. Its boundary is partitioned into relatively open Dirichlet, Neumann and absorbing patches $\Gamma_D,\Gamma_N,\Gamma_A$, resolved by finitely many planar faces. The patches are disjoint and their closures cover $\partial\Omega$. Any patch may be empty. Write $n$ for the outward unit normal, $Q = J \times \Omega$, and $\Sigma_\ell = J \times \Gamma_\ell$ for $\ell = D,N,A$.

For $U = (v,\sigma)$, consider
\[
    \begin{cases}
        M\partial_tU+KU+NU=f & \text{in }Q,\\
        v=g_D & \text{on }\Sigma_D,\\
        \sigma\cdot n=g_N & \text{on }\Sigma_N,\\
        \sigma\cdot n+\alpha v=g_A & \text{on }\Sigma_A,\\
        \gamma_0 U=U_0,
    \end{cases}
    \qquad K(v,\sigma)=(-\divv\sigma,-\nabla v).
\]
Here $\alpha > 0$ is fixed, $f \in L^2(Q)^{d+1}$ and $U_0 \in L^2(\Omega)^{d+1}$. The boundary data spaces and their weak interpretation are specified below. The matrix multiplication operators satisfy
\[
    M \in W^{1,\infty}(J;L^\infty(\Omega)^{(d+1)\times(d+1)}),
    \qquad
    N \in L^\infty(Q)^{(d+1)\times(d+1)},
\]
with $M$ symmetric and uniformly positive. Spatial jumps are allowed.

We use $H,W,E$ and $b_n$ from Remark~\ref{rem:wave-operator}. Let $H_D^1$ denote the subspace of $H^1(\Omega)$ with zero trace on $\Gamma_D$. The homogeneous spatial domains are
\begin{equation}\label{eq:mixed-boundary-domains}
\begin{aligned}
    V
    &= \set{(v,\sigma) \in H_D^1\times H(\divv;\Omega) \colon
        b_n(\sigma,z)+\alpha(v,z)_{\Gamma_A}=0
        \ (z \in H_D^1)},\\
    \Vad
    &= \set{(w,\zeta) \in H_D^1\times H(\divv;\Omega) \colon
        b_n(\zeta,z)-\alpha(w,z)_{\Gamma_A}=0
        \ (z \in H_D^1)}.
\end{aligned}
\end{equation}

\begin{proposition}[Homogeneous mixed boundary problem]
\label{prop:mixed-spatial-realization}
The standing assumptions hold with $B = K|_V$ and $B^\ast = -K|_{\Vad}$. For $u = (v,\sigma) \in V$ and $z = (w,\zeta) \in \Vad$,
\begin{equation}\label{eq:absorbing-dissipation}
    (Bu,u)_H = \alpha\norm{v}_{L^2(\Gamma_A)}^2,
    \qquad
    (B^\ast z,z)_H = \alpha\norm{w}_{L^2(\Gamma_A)}^2.
\end{equation}
Consequently, $A|_{X_0} \colon X_0 \to \cF$ is an isomorphism. For every $(f,U_0) \in \cF$, the problem with $g_D=g_N=g_A=0$ has a unique solution $U \in X_0 \cap C([0,T];H)$ with $U(0)=U_0$, satisfying the estimates of Theorem~\ref{thm:homogeneous-isomorphism}.
\end{proposition}

\begin{proof}
Both spaces in~\eqref{eq:mixed-boundary-domains} are closed in $W$ and contain $E$. We verify one equivalence which we will also use for nonzero data. For $u=(v,\sigma)\in W$ and $\xi\in L^2(\Gamma_A)$,
\begin{equation}\label{eq:mixed-boundary-test}
\begin{aligned}
    & b(u,(w,\zeta))=(\xi,w)_{\Gamma_A}
                \quad ((w,\zeta)\in\Vad)\\
    &\quad\Longleftrightarrow\quad
      v\in H_D^1,\quad b_n(\sigma,w)+\alpha(v,w)_{\Gamma_A}
              =(\xi,w)_{\Gamma_A}\quad(w\in H_D^1).
\end{aligned}
\end{equation}
Assume the first line. By~\cite[Corollary~31.20]{EG21} we may prescribe the normal trace of an $H(\divv;\Omega)$ field arbitrarily in $H^{-1/2}(\partial\Omega)$, in particular in $L^2(\partial\Omega)$. Choose $\zeta$ with normal trace equal to $v$ on $\Gamma_D$ and zero elsewhere. Then $(0,\zeta)\in\Vad$ and
\[
    0=b(u,(0,\zeta))=b_n(\zeta,v)=\norm{v}_{\Gamma_D}^2.
\]
Thus $v\in H_D^1$.

Next fix any $w\in H_D^1$ and choose $\zeta_w$ with normal trace $\alpha w$ on $\Gamma_A$ and zero elsewhere. The plus sign gives $b_n(\zeta_w,s)=\alpha(w,s)_{\Gamma_A}$ for all $s\in H_D^1$, so $z_w=(w,\zeta_w)\in\Vad$. Testing with $z_w$ gives
\[
   (\xi,w)_{\Gamma_A}=b(u,z_w)=b_n(\sigma,w)+\alpha(w,v)_{\Gamma_A}.
\]
Conversely, if the second line holds, every $(w,\zeta)\in\Vad$ satisfies $b_n(\zeta,v)=\alpha(w,v)_{\Gamma_A}$ since $v\in H_D^1$. Substitution gives the first line.

With $\xi=0$ and the sign of $\alpha$ reversed, the calculation interchanges $V$ and $\Vad$. Thus $\Vad$ consists precisely of the fields annihilating $V$ under $b$. Lemma~\ref{lem:boundary-form-domains} gives $B^\ast=-K|_{\Vad}$. Testing the two conditions in~\eqref{eq:mixed-boundary-domains} with $v$ and $w$, respectively, gives~\eqref{eq:absorbing-dissipation}. The coefficient hypotheses allow us to apply Theorem~\ref{thm:homogeneous-isomorphism}.
\end{proof}

For the inhomogeneous conditions we use the trace spaces
\[
    \cT_D=\set{v|_{\Gamma_D}\colon v\in H^1(\Omega)},\qquad
    \cT_N=\set{z|_{\Gamma_N}\colon z\in H_D^1}
\]
with the quotient norms, i.e., the least $H^1(\Omega)$ norm of a lift in the respective space.

By the trace theorem, $\cT_D$ is the restriction space $H^{1/2}(\Gamma_D)$. The lifts defining $\cT_N$ vanish on $\Gamma_D$ and may be nonzero on $\Gamma_A$. When $\Gamma_A=\varnothing$, this gives $\cT_N=H_{00}^{1/2}(\Gamma_N)$, the space of traces whose zero extension belongs to $H^{1/2}(\partial\Omega)$.

For spatially regular fields, $g_D(t)\in\cT_D$ prescribes the scalar trace directly. Testing the flux condition with $z\in H_D^1$ removes the unknown normal flux on $\Gamma_D$ and pairs $g_N(t)\in\cT_N'$ with $z|_{\Gamma_N}$. Thus
\begin{equation}\label{eq:weak-normal-flux}
\begin{gathered}
    v(t)|_{\Gamma_D}=g_D(t),\\
    b_n(\sigma(t),z)+\alpha(v(t),z)_{\Gamma_A}
    = \pair{g_N(t)}{z|_{\Gamma_N}}+(g_A(t),z)_{\Gamma_A}
    \quad(z\in H_D^1)
\end{gathered}
\end{equation}
for almost every $t\in J$. The following result extends these conditions to the weak graph and gives sufficient conditions for the admissibility required by Theorem~\ref{thm:boundary-range-and-norm}.

\begin{proposition}[Admissibility of mixed boundary data]
\label{prop:mixed-boundary-admissibility}
Suppose
\begin{equation}\label{eq:dirichlet-neumann-data}
    g_D \in W^{1,1}(J;\cT_D), \qquad
    g_N \in W^{1,1}(J;\cT_N'), \qquad
    g_A \in L^2(\Sigma_A).
\end{equation}
There exists a spatial lift $R_b \in W^{1,1}(J;W)$ satisfying~\eqref{eq:weak-normal-flux} with data $(g_D,g_N,0)$. For any such lift, the functional
\begin{equation}\label{eq:dirichlet-neumann-functional}
    \pair{\lambda}{Z}
    = \int_J b(R_b(t),Z(t)) \dd t
      + \int_{\Sigma_A} g_Aw \dd s \dd t
    \qquad(Z = (w,\zeta) \in \Yar)
\end{equation}
is independent of the lift and extends to an element of $\Gnat$, with
\[
    \norm{\lambda}_{\Gnat}
    \lesssim \norm{g_D}_{W^{1,1}(J;\cT_D)}
    + \norm{g_N}_{W^{1,1}(J;\cT_N')}
    + \alpha^{-1/2}\norm{g_A}_{L^2(\Sigma_A)}.
\]
For every independent $F = (f,U_0) \in \cF$, the unique solution in $X$ is
\[
    U = S_0F + S_\partial\lambda.
\]
For regular $U$, the condition $D_\partial U = \lambda$ agrees with~\eqref{eq:weak-normal-flux}.
\end{proposition}

\begin{proof}
Let $r(t)$ be the lift of $g_D(t)$ of least $H^1(\Omega)$ norm. This lift depends linearly and continuously on $g_D(t)$ by the quotient norm on $\cT_D$. To account for the flux conditions choose $q(t)\in H_D^1$ satisfying
\[
    (q(t),z)_\Omega + (\nabla q(t),\nabla z)_\Omega
    = \pair{g_N(t)}{z|_{\Gamma_N}}
      - \alpha(r(t),z)_{\Gamma_A}
    \qquad(z \in H_D^1).
\]
The right-hand side is bounded by the trace inequality and the definition of $\cT_N$. Riesz representation gives $q(t)$, and interior tests give $\Delta q(t)=q(t)$. Thus $R_b=(r,\nabla q)$ has the required traces by~\eqref{eq:normal-green}. The construction is linear and bounded at each time with the same operator, so
\[
    \norm{R_b}_{W^{1,1}(J;W)}
       \lesssim\norm{g_D}_{W^{1,1}(J;\cT_D)}+\norm{g_N}_{W^{1,1}(J;\cT_N')}.
\]
Two lifts differ by a field with values in $V$. Their boundary forms therefore agree on $\Yar$. Lemma~\ref{lem:spatial-lift} bounds the first term of~\eqref{eq:dirichlet-neumann-functional}. For the second, \eqref{eq:absorbing-dissipation} and~\eqref{eq:adjoint-dissipation-bound} give
\begin{equation}\label{eq:absorbing-observation}
    \alpha\norm{w}_{\Sigma_A}^2
       =\int_J(B^\ast Z,Z)_H\dt\lesssim\norm{Z}_{\Yad}^2 .
\end{equation}
Cauchy--Schwarz gives the stated factor $\alpha^{-1/2}$. The second term vanishes on $\YE$ since $w|_{\partial\Omega}=0$ there. Theorem~\ref{thm:boundary-range-and-norm} yields admissibility and the solution formula.

For regular $U$, testing $D_\partial U=\lambda$ with $\eta(t)z$ for $\eta\in\cD(J)$ and $z=(w,\zeta)\in\Vad$ gives
\[
    b(U(t)-R_b(t),z)=(g_A(t),w)_{\Gamma_A}
\]
almost everywhere, with one exceptional set by separability. Apply~\eqref{eq:mixed-boundary-test} to $U(t)-R_b(t)$ and add back the traces of $R_b(t)$ to obtain~\eqref{eq:weak-normal-flux}. The converse follows by integration.
\end{proof}

In particular, $W^{1,1}(J;L^2(\Gamma_N))$ suffices for $g_N$. With $g_D=g_N=0$ we can measure the remaining mismatch directly in $L^2$. Set
\[
    G_\partial=L^2(\Gamma_A;\alpha^{-1}\dd s),\qquad
    G=L^2(J;G_\partial),\qquad
    R_\partial(w,\zeta)=\alpha w|_{\Gamma_A}.
\]
As in Section~\ref{subsec:boundary-graph-density}, $(R_GZ)(t)=R_\partial(Z(t))$.

\begin{proposition}[Prescribed absorbing norm and regular approximation]
\label{prop:absorbing-admissibility}
The pairing
\[
    \pair{I_Gg}{Z}
    = (g,R_GZ)_G
    = \int_{\Sigma_A} gw \dd s \dd t
    \qquad(Z = (w,\zeta) \in \Yar)
\]
defines a bounded injective map $I_G \colon G \to \Gnat$. Consequently, Theorem~\ref{thm:prescribed-boundary-norm} gives the isomorphism
\[
    (A,\gamma_G) \colon X_G \to \cF \times G.
\]

The fixed spatial representation of Section~\ref{subsec:boundary-graph-density} holds with
\begin{equation}\label{eq:absorbing-boundary-graph}
\begin{gathered}
    W_\partial
    = \set{(v,\sigma) \in H_D^1 \times H(\divv;\Omega) \colon
        \exists\,h \in L^2(\Gamma_A),\
        b_n(\sigma,z) = (h,z)_{\Gamma_A}
        \ (z \in H_D^1)}, \\
    \gamma_\partial(v,\sigma) = h+\alpha v|_{\Gamma_A}.
\end{gathered}
\end{equation}
Here $h$ is the normal trace on $\Gamma_A$, and its defining identity imposes zero normal trace on $\Gamma_N$. For fixed $\alpha > 0$, the $W_\partial$ norm is equivalent to
\[
    \left(
        \norm{v}_{H^1(\Omega)}^2
        + \norm{\sigma}_{H(\divv;\Omega)}^2
        + \norm{h}_{L^2(\Gamma_A)}^2
    \right)^{1/2}.
\]
The space $\XregG = H^1(J;H) \cap L^2(J;W_\partial)$ is dense in $X_G$, and its fields satisfy $\gamma_G U = \sigma \cdot n+\alpha v$ on $\Sigma_A$.
\end{proposition}

\begin{proof}
The trace inequality makes $R_\partial$ bounded on $\Vad$, and $R_\partial E=\{0\}$. For the tests $z_w$ in the proof of Proposition~\ref{prop:mixed-spatial-realization}, $R_\partial z_w=\alpha w|_{\Gamma_A}$. Smooth traces supported inside the absorbing faces are dense in $G_\partial$. The weight $\alpha^{-1}$ in the inner product cancels one factor of $\alpha$, so
\[
    \norm{R_GZ}_G^2=\int_{\Sigma_A}\alpha^{-1}\abs{\alpha w}^2\dd s\dt
    =\alpha\norm{w}_{\Sigma_A}^2\lesssim\norm{Z}_{\Yad}^2
\]
by~\eqref{eq:absorbing-observation}. Proposition~\ref{prop:boundary-observation} and Theorem~\ref{thm:prescribed-boundary-norm} give the asserted maps.

By~\eqref{eq:spatial-boundary-trace}, $u\in W_\partial$ with $\gamma_\partial u=\xi$ precisely when the first line of~\eqref{eq:mixed-boundary-test} holds. The second line gives~\eqref{eq:absorbing-boundary-graph} with $h=\xi-\alpha v|_{\Gamma_A}$. The scalar trace estimate yields norm equivalence, and Proposition~\ref{prop:boundary-graph-density} gives regular approximation.
\end{proof}

For acoustics with unit impedance, the reflection coefficient $r\in(-1,1)$ in~\cite[Section~5]{BH21} gives $\alpha=(1-r)/(1+r)$ and rescales the datum by $2/(1+r)$. Pure pressure and normal velocity correspond to $r=-1$ and $r=1$, respectively.

\subsection{Other equations and boundary conditions}
\label{subsec:other-applications}
Throughout these examples we assume the coefficients and operator domains satisfy Assumption~\ref{ass:realization-and-coefficients}. A prescribed boundary norm also requires an embedding into $\Gnat$ for the chosen data.

\noindent\textbf{Maxwell equations.}
For $U=(\mathbf{E},\mathbf{H})$ in three dimensions, take
\[
    W=H(\curl;\Omega)^2,
    \qquad K(\mathbf{E},\mathbf{H})=(-\curl\mathbf{H},\curl\mathbf{E}),
\]
with $M=\diag(\varepsilon,\mu)$ and
$N=\partial_t M+\diag(\Sigma,0)$
for permittivity $\varepsilon$, permeability $\mu$ and conductivity $\Sigma$. Mixed electric and magnetic conditions and periodic conditions are spatially conservative. Impedance conditions take the form
$n\times\mathbf{H}+Y\mathbf{E}_{\mathrm{tan}}=0$
with fixed bounded uniformly positive surface admittance $Y$~\cite{EK22}. The Gauss laws require compatible data.

\noindent\textbf{Elastodynamics.}
For velocity $v$ and symmetric stress $\sigma$, take
\[
    W=H^1(\Omega)^d\times H(\Div;\Omega;\mathbb S),
    \qquad K(v,\sigma)=(-\Div\sigma,-e(v)),
\]
where $\mathbb S$ denotes symmetric tensors, $\Div$ is row-wise divergence and
$e(v)=\frac{1}{2}(\nabla v+\nabla v^\top)$.
Density $\rho$ and compliance $S$ give $M=\diag(\rho I,S)$. Using $\partial_t(S\sigma)$ gives $N=\diag(0,\partial_t S)$.
Conditions include prescribed velocity or traction, mixed and periodic conditions, and $\sigma n+Zv=0$ with fixed bounded symmetric positive semidefinite $Z$. Related space-time least squares treats laminated composites~\cite{SMTR06}.

\noindent\textbf{Linear rotating shallow water.}
For elevation $\eta$ and discharge $q$ in two dimensions, use $U=(\eta,-q)$ and the scalar--vector $W,K$, with
\[
    M=\diag(1,(g_\ast h)^{-1}I),
    \qquad N=\diag(0,(g_\ast h)^{-1}(f_cR+rI)).
\]
Here $h>0$ is fixed depth, $g_\ast>0$ is gravity,
$R(q_1,q_2)=(-q_2,q_1)$, and $f_c$ and $r\geq0$ are bounded Coriolis and drag coefficients. Conditions include prescribed elevation or flux, closed walls, periodicity and
$q\cdot n=c_{\mathrm{rad}}\eta$
with fixed $c_{\mathrm{rad}}>0$~\cite{ND03}.

\noindent\textbf{Transport and coupled boundaries.}
For $x \in (0,\ell)$, transverse parameter domain $\omega$, $r$ components and speed $c>0$, take
\[
    K=c\partial_x,
    \qquad W=L^2(\omega;H^1(0,\ell;\R^r)),
    \qquad V=\set{u\in W\colon u|_{x=0}=P(u|_{x=\ell})}.
\]
A fixed contraction $P$ on $L^2(\omega;\R^r)$ gives the adjoint condition
$z|_{x=\ell}=P^\ast(z|_{x=0})$
and both spatial sign inequalities. Choices include zero inflow, periodic, antiperiodic and contractive network conditions.

\noindent\textbf{Schr\"odinger evolution.}
Writing $i\partial_t\psi=(-\Delta+p)\psi$ with $\psi=a+ib$ and bounded real $p$ gives
\[
    M=I,
    \qquad K(a,b)=(\Delta b,-\Delta a),
    \qquad N(a,b)=(-pb,pa).
\]
Take $W=D_{\max}\times D_{\max}$, where
$D_{\max}=\set{u\in L^2(\Omega)\colon\Delta u\in L^2(\Omega)}$,
and $V=D_{\mathrm{bc}}\times D_{\mathrm{bc}}$, where $D_{\mathrm{bc}}$ is the real part of the domain of a fixed selfadjoint realization of $-\Delta$ whose domain is invariant under complex conjugation. Examples include Dirichlet, Neumann, real Robin, suitable mixed and periodic conditions. Related space-time least-squares minimization is developed in~\cite{DEG26}.

\noindent\textbf{Beam and plate waves.}
For velocity $v$ and symmetric bending tensor $\Sigma$, take
\[
    W=H^2(\Omega)\times H(\divv\divv;\Omega;\mathbb S),
    \qquad K(v,\Sigma)=(\divv\divv\Sigma,-\nabla^2v),
\]
with $M=\diag(\rho,S_b)$ for density $\rho$ and bending compliance $S_b$. The tensor space requires $\Sigma,\divv\divv\Sigma\in L^2$.
Hessian domains $H_0^2$, $H^2\cap H_0^1$ and $H^2$, paired with their adjoint tensor domains, give clamped, simply supported and free conditions, respectively. Here and for Schr\"odinger evolution, ordinary continuous piecewise affine elements are not spatially conforming.

\noindent\textbf{Heat transport with relaxation.}
The Cattaneo system uses $U=(\theta,-\mathbf j)$ and the scalar--vector $W,K$, with
\[
    M=\diag(c,\tau\bkap^{-1}),
    \qquad N=\diag(0,\bkap^{-1}),
\]
for heat capacity $c>0$, positive relaxation time $\tau$ and conductivity tensor $\bkap$. Conditions prescribe temperature or normal heat flux, or impose
$\mathbf j\cdot n=\alpha(\theta-\theta_{\mathrm{bath}})$,
which gives $g_A=\alpha\theta_{\mathrm{bath}}$. The derivative enters as $M\partial_tU$, and the quadratic energy differs from total heat. Related space-time least-squares spectral elements are studied in~\cite{Dor09}.

\section{Conforming approximation and a heated channel}
\label{sec:channel-approximation}
For the mixed problem of Section~\ref{subsec:mixed-scalar-vector}, conforming approximation in $X_G$ requires control of the normal flux on the absorbing edge. We verify the spatial approximation criterion on the square and illustrate the method for heat transport with relaxation.

Let $\Omega = (0,1)^2$, $J = (0,T)$ and $Q = J \times \Omega$, with
\[
    \Gamma_D = \set{0} \times (0,1), \qquad
    \Gamma_N = (0,1) \times \set{0,1}, \qquad
    \Gamma_A = \set{1} \times (0,1).
\]
Use $G = L^2(\Sigma_A;\alpha^{-1}\dd s \dd t)$ and the corresponding space $X_G$ from Section~\ref{subsec:mixed-scalar-vector}. For continuous piecewise affine functions $S_h$ on a conforming tetrahedral mesh of $Q$ respecting the boundary partition, set
\[
    Z_h = \set{(w,\zeta) \in S_h^3 \colon
        w = 0 \text{ on } \Sigma_D,\quad
        \zeta \cdot n = 0 \text{ on } \Sigma_N}
    \subset X_G.
\]
Initial and absorbing data enter through the least-squares functional~\eqref{eq:prescribed-norm-functional}. For $\Phi = (w,\zeta) \in Z_h$, its residual is
\begin{equation}\label{eq:absorbing-functional}
\begin{aligned}
    \eta(\Phi)^2
    = 2\cJ_G(\Phi;F,g_A)
    &= \norm{f-L\Phi}_{L^2_{M^{-1}}}^2
       + \norm{U_0-\Phi(0)}_{M(0)}^2 \\
    &\quad + \alpha^{-1}
       \norm{g_A-(\zeta \cdot n+\alpha w)}_{L^2(\Sigma_A)}^2.
\end{aligned}
\end{equation}
Denote the unique minimizer by $U_h$ and set $\eta_h = \eta(U_h)$.

\begin{corollary}[Convergence for absorbing boundary data]
\label{cor:piecewise-affine-convergence}
Let $\alpha > 0$ and let $M,N$ satisfy the assumptions of Section~\ref{subsec:mixed-scalar-vector}. For any shape-regular family of the preceding meshes with maximal diameter $h \to 0$,
\[
    \lim_{h \to 0}\inf_{\Phi_h \in Z_h}\norm{U-\Phi_h}_{X_G} = 0
    \qquad(U \in X_G).
\]
Consequently, the least-squares minimizers converge in $X_G$ and $\eta_h \to 0$ for every $F \in \cF$ and $g_A \in G$.
\end{corollary}

\begin{proof}
We verify the spatial core required by Theorem~\ref{thm:spatial-core-convergence}. For $v\in H_D^1$, extend $v$ oddly across $x=0$ and evenly across the other edges, one coordinate at a time. The zero trace on $x=0$ makes the extension $H^1$ on a neighbourhood of the closed square. Convolution with a smooth mollifier even in each coordinate preserves the zero value at $x=0$ and gives convergence in $H^1(\Omega)$.

For the vector component, let $h\in L^2(0,1)$ be the normal trace of $\sigma$ on $\Gamma_A$ from~\eqref{eq:absorbing-boundary-graph}. The lift
\[
    (Rh)(x,y)=(xh(y),0),\qquad \divv(Rh)=h(y)
\]
satisfies $b_n(Rh,z)=(h,z)_{\Gamma_A}$ for $z\in H_D^1$, by integration in $x$. Hence $\sigma-Rh$ belongs to the closed subspace
\[
    W_0=\set{\rho\in H(\divv;\Omega)\colon b_n(\rho,z)=0\ (z\in H_D^1)}.
\]
We claim that smooth vector fields with zero normal component on $\Gamma_N\cup\Gamma_A$ are dense in $W_0$. Let $\rho\in W_0$ be orthogonal to these fields in $H(\divv;\Omega)$, and set $p=\divv\rho$. Then
\[
    (\rho,\zeta)_\Omega+(p,\divv\zeta)_\Omega=0
\]
for every such $\zeta$. Compactly supported tests give $\nabla p=\rho$, so $p\in H^1(\Omega)$. Taking $\zeta=((1-x)q(y),0)$ with $q\in C_c^\infty(0,1)$, we obtain
\[
    0=b_n(\zeta,p)=-\int_0^1 q(y)p(0,y)\,\dy.
\]
Thus $p\in H_D^1$. Testing the condition on $\rho$ with $p$ gives
\[
    0=b_n(\rho,p)=\norm{p}_\Omega^2+\norm{\rho}_\Omega^2.
\]
This proves the claim.

Choose smooth $\rho_j$ as above approximating $\sigma-Rh$ in $H(\divv;\Omega)$ and $h_j\in C_c^\infty(0,1)$ approximating $h$ in $L^2(0,1)$. Then $\rho_j+Rh_j$ converges to $\sigma$ in $H(\divv;\Omega)$, with normal trace $h_j$ on $\Gamma_A$ and zero normal trace on $\Gamma_N$. Together with the scalar approximation this gives a smooth spatial core in $W_\partial$.

For a product $\Phi$ of a smooth time function and a field from this core, the nodal interpolant $I_h\Phi$ preserves the two homogeneous conditions on the fitted faces. The coefficient bounds, the trace theorem on $Q$ and the standard interpolation estimate give
\[
    \norm{\Phi-I_h\Phi}_{X_G}
        \lesssim \norm{\Phi-I_h\Phi}_{H^1(Q)^3}
        \lesssim h\norm{\Phi}_{H^2(Q)^3}.
\]
Theorem~\ref{thm:spatial-core-convergence} and Proposition~\ref{prop:conforming-least-squares} complete the proof.
\end{proof}

For the numerical example, take $T = 2$, $\tau = 0.08$ and $\alpha = 4$. With zero initial state, solve
\[
\begin{gathered}
    \partial_t\theta + \divv\mathbf j = 0, \qquad
    \tau\partial_t\mathbf j + \mathbf j = -\bkap\nabla\theta
    \quad\text{in } Q, \\
    \theta = 0 \text{ on } \Sigma_D, \qquad
    \mathbf j \cdot n = 0 \text{ on } \Sigma_N, \qquad
    -\mathbf j \cdot n + \alpha\theta = g_A
    \text{ on } \Sigma_A.
\end{gathered}
\]
Define
\[
    S(z) =
    \begin{cases}
        0, & z \leq 0, \\
        10z^3-15z^4+6z^5, & 0 < z < 1, \\
        1, & z \geq 1,
    \end{cases}
\]
and set
\[
\begin{aligned}
    \bkap(t,x,y)
    &= (1+0.15t)\diag(k_x(t,x),k_y(y)), \\
    k_x(t,x)
    &= 0.12-0.09\left[1-S\left(\frac{t-0.9}{0.6}\right)\right]
       \mathbf{1}_{(0.45,0.55)}(x), \\
    k_y(y)
    &= 0.002+0.004\mathbf{1}_{(0.25,0.75)}(y), \\
    g_A(t,y)
    &= \alpha S(t/0.5)
       \left[\max\set{1-16(y-\frac{1}{2})^2,0}\right]^3.
\end{aligned}
\]

In the scalar--vector formulation, $U = (\theta,-\mathbf j)$, $f = 0$, $U_0 = 0$,
$M = \diag(1,\tau\bkap^{-1})$ and $N = \diag(0,\bkap^{-1})$.
These coefficients satisfy the standing assumptions, with
$(20/39)I \leq M \leq 40I$ and $\Qe \leq 0$.

\begin{figure}[htbp]
    \centering
    \includegraphics[width=.94\linewidth]{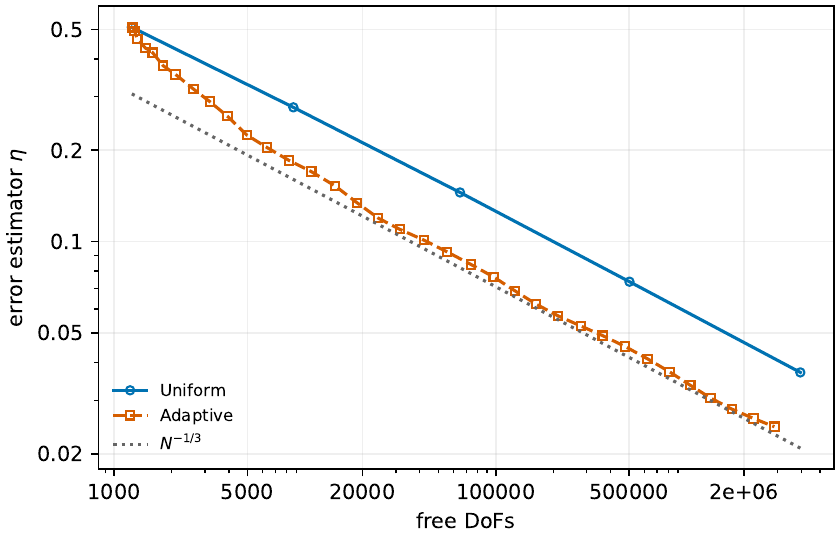}
    \caption{Residual $\eta_h$ versus $\dim Z_h$ under uniform and adaptive refinement.}
    \label{fig:channel-convergence}
\end{figure}

In Figure~\ref{fig:channel-convergence}, the residual decreases under both refinement strategies. The last part of the adaptive curve is nearly parallel to the reference line of slope $-1/3$. At comparable numbers of degrees of freedom the adaptive meshes give the smaller residual. Corollary~\ref{cor:piecewise-affine-convergence} assumes that the maximum mesh diameter tends to zero, including under adaptive refinement.

For $e_h = U-U_h$, exact residual integration gives
\begin{equation}\label{eq:channel-error-identity}
    \norm{e_h}_{X_G}^2
    = \norm{e_h}_X^2+\norm{g_A-\gamma_G U_h}_G^2
    = \norm{e_h}_{L^2_M}^2+\eta_h^2.
\end{equation}

On the starting mesh the residual is about $45\%$ larger than the error in $X$, but already close to the error in $X_G$. The state error is estimated using an independent numerical reference. The effectivity indices are
\[
\begin{array}{lcc}
    \toprule
    \text{Mesh} & \eta_h/\norm{e_h}_X & \eta_h/\norm{e_h}_{X_G}\\
    \midrule
    \text{Initial}         & 1.4512 & 0.9867\\
    \text{Final uniform}   & 1.0022 & 0.9996\\
    \text{Final adaptive}  & 1.0008 & 0.9999\\
    \bottomrule
\end{array}
\]
Indeed, subtracting the two expressions in~\eqref{eq:channel-error-identity} gives
\[
    \eta_h^2-\norm{e_h}_X^2
       =\norm{g_A-\gamma_G U_h}_G^2-\norm{e_h}_{L^2_M}^2.
\]
On the starting mesh the absorbing boundary mismatch exceeds the weighted state error. On both final meshes the ratio in the last column is close to one, so the weighted state error is small compared with the residual.

The \href{https://github.com/Rsmeets99/spacetime-ls}{experiment repository}\footnote{\url{https://github.com/Rsmeets99/spacetime-ls}} contains the code, data, reproduction instructions and checks on the reference solution, quadrature and solver tolerance.

\appendix
\section{One-sided integration by parts}
\label{sec:integration-by-parts}
In Lemma~\ref{lem:weak-evolution} we take $E=\Vad$, $u=Z$ and $v=MU$. Although $Z(T)=0$ in $H$, the trace $(MU)(T)$ is initially known only in $(\Vad)'$. We average forward in time to preserve $Z(T)=0$ and avoid a pairing at $T$.
\begin{lemma}[One-sided integration by parts]\label{lem:one-sided-integration-by-parts}
Let $E \hookrightarrow H \hookrightarrow E'$ be a Gelfand triple as in Section~\ref{subsec:notation}. If $u \in L^2(J;E) \cap H^1(J;H)$ and $v \in L^2(J;H) \cap H^1(J;E')$ satisfy $u(T) = 0$ and $v(0) \in H$, then
\begin{equation}\label{eq:one-sided-product-identity}
    \int_0^T [(\pt u(t),v(t))_H+\pair{\pt v(t)}{u(t)}] \dd t
    = -(u(0),v(0))_H.
\end{equation}
Here $v(0)$ is its $E'$ trace represented in $H$. If instead $u(0) = 0$ and $v(T) \in H$, the right side is $(u(T),v(T))_H$.
\end{lemma}

\begin{proof}
Extend $u$ by zero beyond $T$, writing $\widetilde u$ for the extension. Since $u(T)=0$ in $H$, the extension belongs to $H^1(0,T+1;H)$ with derivative $\widetilde{\pt u}$. For $0<\varepsilon<1$ take the forward average
\[
    u^\varepsilon(t)=\frac{1}{\varepsilon}\int_t^{t+\varepsilon}\widetilde u(s)\,\ds,
    \qquad
    \pt u^\varepsilon(t)=\frac{\widetilde u(t+\varepsilon)-\widetilde u(t)}{\varepsilon}.
\]
For fixed $\varepsilon$ the difference quotient belongs to $L^2(J;E)$. Hence $u^\varepsilon\in H^1(J;E)$ and $u^\varepsilon(T)=0$ in $E$. In $H$ the same quotient is the forward average of $\widetilde{\pt u}$. Continuity of translations therefore gives
\[
    u^\varepsilon\to u\quad\text{in } L^2(J;E)\cap H^1(J;H).
\]
Apply the product rule to $t\mapsto\pair{v(t)}{u^\varepsilon(t)}_{E',E}$. We obtain
\[
    \int_0^T \big[(\pt u^\varepsilon,v)_H+\pair{\pt v}{u^\varepsilon}\big]\dt
        =-\pair{v(0)}{u^\varepsilon(0)}
        =-(u^\varepsilon(0),v(0))_H .
\]
Cauchy--Schwarz gives convergence of both integrals. Since $u^\varepsilon(0)\to u(0)$ in $H$, this proves~\eqref{eq:one-sided-product-identity}. Time reversal gives the second assertion.
\end{proof}

\raggedbottom
\section*{Acknowledgements}
The author used generative AI tools to assist with the preparation and revision of the manuscript and to explore alternative proof strategies. The author takes full responsibility for the mathematical content of this work.

\bibliographystyle{alpha}
\bibliography{main}
\enlargethispage{2\baselineskip}
\end{document}